\PassOptionsToPackage{nopatch=footnote}{microtype}
\RequirePackage{fix-cm}
\documentclass[12pt]{article}
\usepackage[nonatbib, preprint]{souls2014}
\usepackage[numbers,sort&compress]{natbib}
\usepackage{etoolbox}
\usepackage{pdflscape}
\usepackage{amsmath,amssymb,amsthm}
\usepackage{mathtools}
\usepackage{bm}
\usepackage{graphicx}
\usepackage{booktabs}
\usepackage{longtable}
\usepackage{multirow}
\usepackage{array}
\usepackage{tabularx}
\usepackage{float}
\usepackage{placeins}
\usepackage{algorithm}
\usepackage{algpseudocode}
\usepackage{setspace}
\usepackage{xcolor}
\hypersetup{hidelinks}

\makeatletter
\appto\@floatboxreset{\ifdefstring{\@captype}{table}{\small}{}}
\makeatother
\AtBeginEnvironment{longtable}{\small}
\algrenewcommand{\algorithmiccomment}[1]{\hfill #1}
\makeatletter
\def\BState{\State\hskip-\ALG@thistlm}
\makeatother
\newcolumntype{L}{>{\raggedright\arraybackslash}X}
\allowdisplaybreaks

\begin{document}

\title{Penalty-Free QUBO for Constrained and Continuous Quantum Optimization using Active Sets}

\author{
  Deepshika Dutta \\Artie McFerrin Department of Chemical Engineering\\Texas A\&M University, College Station, TX 77843-3122, USA\\ 
  \texttt{deepshikadutta@tamu.edu}
  \And
  M. M. Faruque Hasan \thanks{Corresponding author: \texttt{hasan@tamu.edu}}\\Artie McFerrin Department of Chemical Engineering\\Texas A\&M University, College Station, TX 77843-3122, USA \\ Texas A\&M Energy Institute, Texas A\&M University, College Station, TX 77843, USA\\
  \texttt{hasan@tamu.edu} \\
}

\maketitle

\begin{abstract}
Constrained optimization hides an underlying discrete structure known as the active set---the subset of inequality constraints that hold as equalities at the solution. We present a quadratic unconstrained binary optimization (QUBO) framework for the identification of this active set. The formulation has two useful properties in the context of quantum optimization. First, the constraints do not enter the QUBO as a ``soft'' penalty for violation, so there are no penalty parameters to tune. Second, binary encoding is applied exclusively to the dual variables (Lagrange multipliers), while the primal variables remain continuous, thereby preserving the precision of an accepted solution. The dual variables obtained from QUBO indicate the active set. The exact primal–dual solution is then recovered by a linear solve and verified against the KKT conditions of the original quadratic program (QP). The framework also extends to nonconvex and nonlinear programs (NLP) through difference-of-convex and sequential quadratic programming (SQP). We test the framework on a set of constrained QP benchmark problems with up to 514 constraints, support vector machines, Lasso and Huber regression, and several model predictive control (MPC) problems. All experiments use simulated annealing as the QUBO solver. All 111 benchmark problems were certified optimal. Random active sets drawn with the same budget did not reproduce these results. This shows that exploiting the active set information offers a promising pathway toward scalable quantum optimization without requiring the discretization of primal variables or the introduction of penalty terms.
\end{abstract}


\begin{sloppypar}

\section{Introduction}
Quantum optimization has received considerable attention in recent years, driven by programmable annealers, gate-based variational algorithms, and classical Ising machines such as digital annealers and coherent Ising machines \citep{mohseni2022}. These solvers are designed for discrete search and minimize a quadratic unconstrained binary optimization (QUBO) problem, or equivalently find low-energy states of an Ising model \citep{lucas2014,glover2019}. Many combinatorial problems, such as graph partitioning, scheduling, and portfolio selection, can be written directly as a QUBO. QUBO solvers have been applied in logistics, finance, machine learning, energy systems, and chemical process operations \citep{kochenberger2014,yarkoni2022,bernal2022perspectives}.

While QUBO only considers discrete decisions by construction, most engineering problems are continuous or mixed-integer. A QUBO solver accepts only binary variables and no constraints, and on physical hardware its coefficients must lie within a limited range \citep{glover2019,zaborniak2021}. A constrained continuous problem, therefore, needs to be reformulated before it can be solved on quantum machines.

Common reformulation techniques typically convert an optimization problem into a single QUBO. Each continuous variable is replaced by a string of bits, and each constraint is added to the objective as a weighted penalty \citep{lucas2014,iftakher2026}. This approach has been used for regression models on annealers and for trust-region subproblems in energy-system design \citep{date2021reg}. This approach works in principle, but computational studies reveal several major challenges. First, the penalty weights must lie in a narrow, problem-dependent range. Too small a weight gives infeasible solutions, and too large a weight makes the objective indistinguishable from hardware noise. Existing rules for setting the weights are conservative or need information unavailable in advance, and finding the best weight is NP-hard \citep{verma2022,garcia2022penalty,alessandroni2025bigm}. Second, the number of qubits grows with the number of variables, the encoding precision, and the slack terms needed for inequality constraints, so even modest problems exceed current devices. Recently, Iftakher et al. \citep{iftakher2026} introduced new encodings and a rolling-precision algorithm that avoids  monolithic high-resolution QUBO and solves a sequence of smaller QUBOs on successively refined discretization grids. While adaptive precision  and unbalanced penalization \citep{carugno2024,montanez2024} reduce the computational  costs, they do not achieve exact precision. The QUBO solvers mostly operate on  heuristics and often fail to provide guarantees on feasibility, let alone solution optimality  \citep{yarkoni2022}.

Other routes to constrained continuous problems have also been explored. Quantum linear-system and interior-point algorithms work with the continuous problem directly, but they require fault-tolerant hardware and efficient loading of data into quantum states \citep{harrow2009,augustino2023,aaronson2015}. Hybrid decomposition methods alternate between a classical continuous subproblem and a binary QUBO subproblem \citep{gambella2020,ajagekar2020quantum}. They are designed for mixed-integer problems, their binary subproblems typically still contain penalties. For a purely continuous problem they leave the QUBO solver nothing to solve. A penalty-free QUBO reformulation of constrained continuous optimization problems, whose size is independent of the number of primal variables and the required solution precision and whose recovered solutions can be certified, remains an open challenge.

Classical methods handle constrained continuous problems routinely. Interior-point, operator-splitting, and first-order methods treat constraints directly and at scale, supported by decades of work on factorization, presolve, scaling, and warm starting \citep{wright1997primal,stellato2020osqp,nocedal2006, biegler2010, frison2020}, and recent algorithms target ill-conditioned nonlinear programs directly \citep{AHMED2026109839}. The classical theory also shows where the combinatorial difficulty of a constrained problem lies. At a solution, a subset of the inequality constraints may be active, meaning they hold with equality. Once this active set is known, the inequality-constrained problem reduces to an equality-constrained one. When solving a quadratic program (QP), this requires a single linear solve \citep{nocedal2006}.

There are several methods for identifying active sets. Primal active-set methods start from a feasible point and add or remove one constraint per iteration until the optimality conditions hold \citep{gill2019practical, forsgren2016primal}. The dual method starts with constrained minimizer and adds violated constraints while keeping the multipliers nonnegative \citep{goldfarb1983, bartlett2006qpschur}. Parametric active-set methods, such as qpOASES, exploit the similarity between successive QPs that appear in model predictive control applications, where a good initial guess of the active set greatly reduces the computation time \citep{ferreau2014qpoases}. Multiparametric programming characterizes the solution of a QP for every active set that can occur over a range of parameters \citep{pistikopoulos2020multi}. Because these methods change the active set one constraint at a time, however, they may need many iterations when many constraints. Recent works have also used machine learning to predict the active sets directly from problem data, so that the solver starts close to the solution \citep{misra2022,schmidtobreick2025}. 

Overall,  studies show that the active set carries the information needed to recover the solution. Each inequality also has a Lagrange multiplier that is zero whenever the constraint is inactive, so the combinatorial part of the problem is described by which multipliers are positive. Because the multipliers are nonnegative, they can be written as binary expansions without any added constraint.

This observation is the basis of the present work. Instead of encoding the continuous variables, we encode the Lagrange multipliers for the inequality constraints. This problem corresponds to the classical dual problem of a QP. A key contribution here is to encode this dual as a QUBO without penalty terms and to certify the solution recovered from it. The nonnegativity of the multipliers is built into the binary representation. As a result, no penalty term is needed, and the number of binary variables depends on the number of inequality constraints rather than on the number of variables or the required precision. The active set returned by the QUBO solver is treated as a candidate. The continuous solution is then recovered classically and accepted only if it satisfies the optimality conditions of the original problem. For a convex QP, these are sufficient for global optimality \citep{boyd2004}.

Training support vector machines (SVM) on a quantum annealer closely resembles this approach, as the dual multipliers are encoded as binary variables \citep{willsch2020}. However, the formulation is specific to the SVM dual and adds a penalty term for the bias equality \(\bm y^{\top}\bm\alpha=0\). In our approach, the multiplier problem is derived for a general convex QP, with equality constraints removed before binary encoding, so no penalty term is needed. The QUBO solution is used to identify a candidate active set, and the recovered solution is accepted only if it satisfies the KKT conditions of the original problem. Classical dual and parametric active-set methods search over the same combinatorial object, but they change the active set one constraint at a time \citep{goldfarb1983,ferreau2014qpoases}, and learned predictors need training data from previously solved instances \citep{misra2022}.

We take the convex QP as the basic building block because its first-order conditions certify optimality. Furthermore, model predictive control, sequential quadratic programming, branch-and-bound, difference-of-convex methods, and the training of Lasso, support vector machine (SVM), and Huber regression models all reduce to sequences of convex QPs \citep{bemporad2002,boggs1995,belotti2013,tao1997convex,tibshirani1996,cortes1995}. We also apply the encoding to machine-learning problems with singular Hessians, to nonconvex QPs through difference-of-convex iterations, and to nonlinear programs through sequential quadratic programming. All experiments use classical simulated annealing as the QUBO solver, and no quantum speedup is claimed.

To summarize, this paper addresses three fundamental questions. First, can a penalty-free QUBO formulation identify the active set of a convex QP without its size depending on the number of primal variables? To this end, we develop a penalty-free encoding of Lagrange multipliers whose size scales with the number of inequality constraints rather than primal variables. Second, can a heuristic QUBO solution be transformed into a certified, high-accuracy solution to the original problem? We address this question by developing a KKT-based certification procedure that accepts a candidate solution only if it satisfies the optimality conditions of the original convex QP. Third, can the proposed approach be extended beyond nonsingular convex QPs to general nonlinear optimization (NLP) problems? We investigate these extensions through difference-of-convex programming and sequential quadratic programming (SQP) frameworks. The proposed approaches are evaluated using benchmark optimization problems, machine learning applications, and engineering case studies.

We organize the article as follows. Section~\ref{sec:background} describes how the active set determines the solution of a QP. Section~\ref{sec:methodology} presents the method for convex QPs, Section~\ref{sec:extension} extends it to nonlinear problems and important applied optimization problems that arise in machine learning and other areas. Section~\ref{sec:experiments} reports the numerical results. Section~\ref{sec:conclusion} concludes the paper.
\section{Constrained Programming and Active Sets}
\label{sec:background}

Consider the convex quadratic program
\begin{equation}
\begin{aligned}
    \underset{\bm x\in\mathbb{R}^{n}}{\operatorname{minimize}}
    \quad &
    \frac{1}{2}\bm x^{\top}\bm Q\bm x+\bm c^{\top}\bm x,
    \\
    \text{subject to}
    \quad &
    \bm A\bm x\leq\bm b,
\end{aligned}
\label{eq:original_qp}
\end{equation}
where \(\bm Q=\bm Q^{\top}\in\mathbb{R}^{n\times n}\) with \(\bm Q\succeq\bm0\), \(\bm c\in\mathbb{R}^{n}\), \(\bm A\in\mathbb{R}^{m\times n}\), and \(\bm b\in\mathbb{R}^{m}\). Problems that also contain equality constraints are first reduced to this form by eliminating the equalities, as described in Appendix~\ref{app:equality_reduction}. This section reviews how the active set determines the solution of \eqref{eq:original_qp} and how classical active-set methods search for it.

To state the optimality conditions, a Lagrange multiplier \(\lambda_i\geq0\) is associated with each inequality constraint, and the Lagrangian of \eqref{eq:original_qp} is defined as
\begin{equation}
    \mathcal L(\bm x,\bm\lambda)
    =
    \frac{1}{2}\bm x^{\top}\bm Q\bm x
    +
    \bm c^{\top}\bm x
    +
    \bm\lambda^{\top}\left(\bm A\bm x-\bm b\right).
\label{eq:bg_lagrangian}
\end{equation}
A point \(\bm x\) is optimal for \eqref{eq:original_qp} if and only if there exists \(\bm\lambda\) such that
\begin{equation}
\begin{aligned}
    \nabla_{\bm x}\mathcal L(\bm x,\bm\lambda)
    =
    \bm Q\bm x+\bm c+\bm A^{\top}\bm\lambda
    &=
    \bm0,
    &
    \bm A\bm x-\bm b
    &\leq
    \bm0,
    \\
    \bm\lambda
    &\geq
    \bm0,
    &
    \lambda_i\left(\bm A_{i:}\bm x-b_i\right)
    &=
    0,
    \quad i=1,\ldots,m.
\end{aligned}
\label{eq:bg_kkt}
\end{equation}
These are the Karush--Kuhn--Tucker (KKT) conditions. Because the problem is convex and the constraints are linear, they are both necessary and sufficient for global optimality \citep{nocedal2006,boyd2004}. We denote a pair that satisfies them by \((\bm x^{\star},\bm\lambda^{\star})\).

 The active set at \(\bm x^{\star}\) is defined as
\begin{equation}
    \mathcal A(\bm x^{\star})
    =
    \left\{
        i:\bm A_{i:}\bm x^{\star}=b_i
    \right\}.
\label{eq:bg_active_set}
\end{equation}
Constraints outside \(\mathcal A(\bm x^{\star})\) have zero multipliers. An active constraint is strongly active if \(\lambda_i^{\star}>0\) and weakly active if \(\lambda_i^{\star}=0\). A solution with a weakly active constraint is called degenerate. Otherwise, the active set equals the set of positive multipliers. 

Suppose a set \(\mathcal W\) is chosen as the active set. For each \(i\notin\mathcal W\), we set \(\lambda_i=0\). For each \(i\in\mathcal W\), we impose \(\bm A_{i:}\bm x=b_i\). Either way, the product \(\lambda_i(\bm A_{i:}\bm x-b_i)\) is zero, so complementarity is satisfied by construction. Because the multipliers outside \(\mathcal W\) are zero, only the columns of \(\bm A^{\top}\) indexed by \(\mathcal W\) remain in the stationarity condition. The KKT conditions therefore reduce to \begin{equation} \begin{aligned}
    \bm Q\bm x+\bm c+\bm A_{\mathcal W}^{\top}\bm\lambda_{\mathcal W}
    &=\bm0,
    \\
    \bm A_{\mathcal W}\bm x
    &=\bm b_{\mathcal W},
\end{aligned}
\label{eq:bg_eqp_eqs}
\end{equation}
where \(\bm A_{\mathcal W}\) and \(\bm b_{\mathcal W}\) contain the rows of \(\bm A\) and \(\bm b\) indexed by \(\mathcal W\). Both equations are linear in \(\bm x\) and \(\bm\lambda_{\mathcal W}\). Written in matrix form, they give the linear system
\begin{equation}
\begin{bmatrix}
    \bm Q & \bm A_{\mathcal W}^{\top}
    \\
    \bm A_{\mathcal W} & \bm0
\end{bmatrix}
\begin{bmatrix}
    \bm x
    \\
    \bm\lambda_{\mathcal W}
\end{bmatrix}
=
\begin{bmatrix}
    -\bm c
    \\
    \bm b_{\mathcal W}
\end{bmatrix}.
\label{eq:bg_eqp}
\end{equation}

The remaining KKT conditions are not part of this system and are checked afterward. These are feasibility of the constraints outside \(\mathcal W\), \(\bm A_{i:}\bm x\leq b_i\) for \(i\notin\mathcal W\), and nonnegativity of the multipliers, \(\bm\lambda_{\mathcal W}\geq\bm0\). If \(\mathcal W=\mathcal A(\bm x^{\star})\), both checks pass, and \eqref{eq:bg_eqp} gives the optimal primal and dual solution directly \citep{nocedal2006,fletcher2000}. When the solution is nondegenerate, at least one check fails for any other \(\mathcal W\). Either a constraint outside \(\mathcal W\) is violated, or a multiplier in \(\bm\lambda_{\mathcal W}\) is negative. Finding the active set is therefore the difficult part of a constrained QP. Since each of the \(m\) constraints is either active or inactive, there are \(2^{m}\) possible sets.

As an example, consider the problem with \(n=2\) and \(m=2\),
\begin{equation}
\begin{aligned}
    \underset{\bm x\in\mathbb{R}^{2}}{\operatorname{minimize}}
    \quad &
    \frac{1}{2}\left(x_1^2+x_2^2\right)-2x_1-x_2,
    \\
    \text{subject to}
    \quad &
    x_1\leq1,
    \qquad
    x_1+x_2\leq2.5.
\end{aligned}
\label{eq:bg_example}
\end{equation}
Its unconstrained minimizer is \((2,1)\). Table~\ref{tab:bg_example} lists the solution of \eqref{eq:bg_eqp} for each of the four possible sets.
\begin{table}[H]
\centering
\small
\caption{Solution of Example \eqref{eq:bg_example}.}
\label{tab:bg_example}
\begin{tabular}{cccl}
\hline
\(\mathcal W\) & \(\bm x\) & \(\bm\lambda\) & Outcome \\
\hline
\(\varnothing\) & \((2,\,1)\) & \((0,\,0)\) & rejected, all violated \\
\(\{1\}\) & \((1,\,1)\) & \((1,\,0)\) & all KKT conditions hold \\
\(\{2\}\) & \((1.75,\,0.75)\) & \((0,\,0.25)\) & rejected, \(x_1\leq1\) violated \\
\(\{1,2\}\) & \((1,\,1.5)\) & \((1.5,\,-0.5)\) & rejected, \(\lambda_2<0\) \\
\hline
\end{tabular}
\end{table}
Only \(\mathcal W=\{1\}\) satisfies every condition in equation \eqref{eq:bg_kkt}, so \(\bm x^{\star}=(1,1)\) with \(\bm\lambda^{\star}=(1,0)\) is the global minimizer. The other three sets show the two ways a wrong set fails. With \(\mathcal W=\varnothing\) and \(\mathcal W=\{2\}\), the first constraint is left out and the resulting point violates it. With \(\mathcal W=\{1,2\}\), the second constraint is forced to hold with equality although it should not, and its multiplier becomes negative.
\section{Active Set Identification using QUBO}
\label{sec:methodology}
\begin{figure}[H]
\centering
\includegraphics[width=\textwidth]{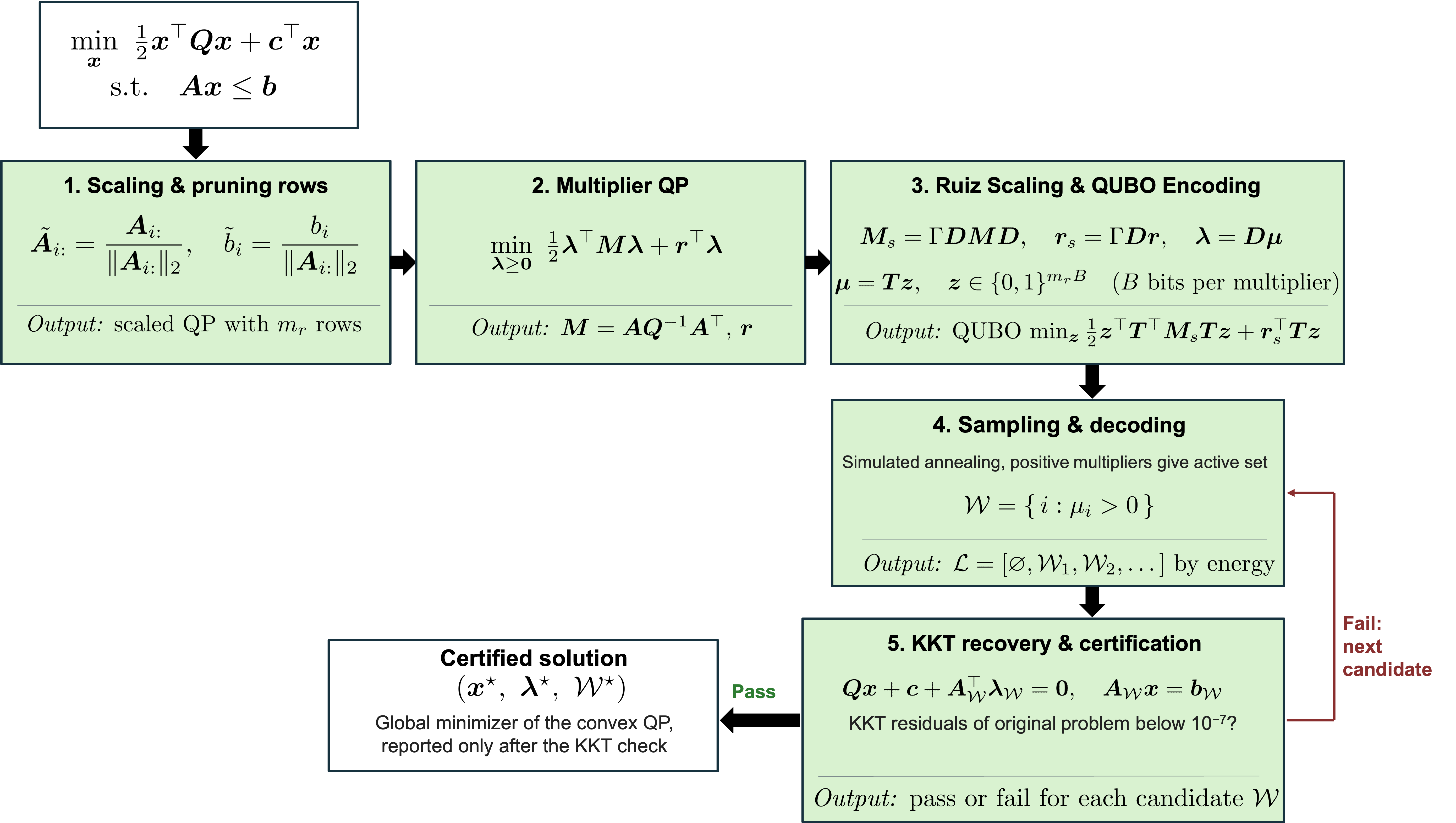}
\caption{ Workflow of the QUBO-based active-set method for a convex QP, with equality constraints removed beforehand. The rows are scaled and pruned (1), the primal variables are eliminated to give the multiplier
QP (2), which is Ruiz scaled and encoded as a QUBO (3). Annealing samples give candidate active sets \(\mathcal W\) (4), and each candidate is accepted only if the recovered solution satisfies the KKT conditions
of the original problem (5). Otherwise the next candidate is tried.}
\label{fig:algo}
\end{figure}

Figure~\ref{fig:algo} shows the overall workflow of QUBO-based active set identification and solution of equation \eqref{eq:original_qp}. As discussed in Section~\ref{sec:background}, once the active set of equation \eqref{eq:original_qp} is known, its solution comes from the linear system in equation \eqref{eq:bg_eqp}, and the KKT conditions from equation \eqref{eq:bg_kkt} tell us whether a guessed active set is correct. The goal, therefore, is to generate good guesses of the active set using a QUBO solver. Each guess is then solved and checked classically. This requires five steps. The problem is first rescaled so that all coefficients are comparable. It is then rewritten in terms of the multipliers alone, since the multipliers are what reveal the active set. The multiplier problem is encoded in binary to form a QUBO, and the QUBO samples are decoded into candidate active sets. Finally, each candidate is solved and certified.

The first step is rescaling. The multipliers will later be represented on a finite grid with only a few bits each. If some coefficients of the problem are much larger than others, the large ones dominate the QUBO, and the grid cannot resolve the small ones. To avoid this, the objective is scaled by its largest coefficient,
\begin{equation}
    \alpha
    =
    \max\left\{\|\bm Q\|_{\max},\|\bm c\|_{\infty}\right\},
    \qquad
    \widetilde{\bm Q}=\frac{\bm Q}{\alpha},
    \qquad
    \widetilde{\bm c}=\frac{\bm c}{\alpha},
\label{eq:objective_normalization}
\end{equation}
where \(\|\bm Q\|_{\max}=\max_{i,j}|Q_{ij}|\), and \(\alpha=1\) if both terms are zero. Each constraint row is scaled by its Euclidean norm,
\begin{equation}
    \widetilde{\bm A}_{i:}=\frac{\bm A_{i:}}{\|\bm A_{i:}\|_2},
    \qquad
    \widetilde b_i=\frac{b_i}{\|\bm A_{i:}\|_2}.
\label{eq:constraint_normalization}
\end{equation}
Dividing by a positive number changes neither the feasible region nor the minimizer, so this step is safe. Rows that are numerically zero, and rows implied by a parallel row with a tighter bound, are then removed, since they can never decide the solution and would only enlarge the QUBO. The \(m_r\) retained rows are indexed by \(\mathcal K\). For simplicity, the scaled and reduced data are denoted again by \(\bm Q\), \(\bm c\), \(\bm A\), and \(\bm b\) below.

The second step rewrites the problem in terms of the multipliers, since Section~\ref{sec:background} showed that the positive multipliers identify the active set. 

To obtain a problem in \(\bm\lambda\) alone, we eliminate \(\bm x\) from the Lagrangian \eqref{eq:bg_lagrangian} in four steps. First, for a fixed \(\bm\lambda\geq\bm0\), the Lagrangian \eqref{eq:bg_lagrangian} is a convex quadratic in \(\bm x\), minimized where \(\nabla_{\bm x}\mathcal L(\bm x,\bm\lambda)=\bm0\). When \(\bm Q\) is nonsingular, this gives \(\bm x\) as a function of \(\bm\lambda\),
\begin{equation}
    \bm x(\bm\lambda)=-\bm Q^{-1}\bm (\bm c+\bm A^{\top}\bm\lambda),
    \qquad
    \bm s=\bm c+\bm A^{\top}\bm\lambda.
\label{eq:x_of_lambda}
\end{equation}
Second, substituting \(\bm x(\bm\lambda)\) into equation \eqref{eq:bg_lagrangian} gives the dual function
\begin{equation}
    \mathcal L\bigl(\bm x(\bm\lambda),\bm\lambda\bigr)
    =
    \frac{1}{2}\bm s^{\top}\bm Q^{-1}\bm s
    -\bm s^{\top}\bm Q^{-1}\bm s
    -\bm b^{\top}\bm\lambda
    =
    -\frac{1}{2}\bm s^{\top}\bm Q^{-1}\bm s
    -\bm b^{\top}\bm\lambda,
\label{eq:dual_function}
\end{equation}
which depends on \(\bm\lambda\) only. Third, the dual problem maximizes \eqref{eq:dual_function} over \(\bm\lambda\geq\bm0\). For a convex QP with linear constraints, strong duality holds, and the maximizer is the multiplier \(\bm\lambda^{\star}\) of \eqref{eq:bg_kkt} \citep{boyd2004}. Maximizing \eqref{eq:dual_function} is the same as minimizing its negative,
\begin{equation}   
\underset{\bm\lambda\geq\bm0}{\operatorname{minimize}}
    \quad
    \frac{1}{2}\bm s^{\top}\bm Q^{-1}\bm s+\bm b^{\top}\bm\lambda.
\label{eq:dual_negated}
\end{equation}
Fourth, expanding \(\bm s=\bm c+\bm A^{\top}\bm\lambda\) and dropping the constant \(\frac{1}{2}\bm c^{\top}\bm Q^{-1}\bm c\) gives the multiplier-based QP
\begin{equation}
    \underset{\bm\lambda\geq\bm0}{\operatorname{minimize}}
    \quad
    \frac{1}{2}\bm\lambda^{\top}\bm M\bm\lambda+\bm r^{\top}\bm\lambda,
    \qquad
    \bm M=\bm A\bm Q^{-1}\bm A^{\top},
    \qquad
    \bm r=\bm b+\bm A\bm Q^{-1}\bm c.
\label{eq:multiplier_based_qp}
\end{equation}
The solution is \(\bm\lambda^{\star}\), so its positive entries identify the active set of equation \eqref{eq:original_qp}. This form suits a QUBO for two reasons. Its only constraint is \(\bm\lambda\geq\bm0\), which a binary encoding satisfies automatically, as shown below. Second, the off-diagonal entries of \(\bm M\) describe how the multipliers interact, meaning whether one constraint is active depends on whether another is, which is exactly the pairwise structure a QUBO represents. In practice, \(\bm Q^{-1}\) is not computed explicitly. The eigendecomposition \(\bm Q=\bm V\bm\Lambda\bm V^{\top}\) is computed once, and products with \(\bm Q^{-1}\) are evaluated as \(\bm V\bm\Lambda^{-1}\bm V^{\top}\). The same decomposition shows whether \(\bm Q\) is singular and gives the regularized inverse used below at no extra cost.

If \(\bm Q\) is singular, then \(\bm Q^{-1}\) does not exist. We then replace \(\bm Q\) with the regularized matrix \(\bm Q_{\delta}=\bm Q+\delta\bm I\), with \(\delta>0\), which is nonsingular, and form
\begin{equation}
    \bm M_{\delta}=\bm A\bm Q_{\delta}^{-1}\bm A^{\top},
    \qquad
    \bm r_{\delta}=\bm b+\bm A\bm Q_{\delta}^{-1}\bm c.
\label{eq:tikhonov_proposal}
\end{equation}
This changes the problem slightly, but it is used only to generate candidate active sets. The candidates are later solved with the exact \(\bm Q\) and checked against \eqref{eq:bg_kkt}, so \(\delta\) can affect which candidates are generated but never which are accepted. A singular \(\bm Q\) also allows the problem to be unbounded below, in which case no candidate could pass the check. A test for this case is run before encoding and is described in Appendix~\ref{app:preprocessing}. We set \(\delta=10^{-4}\max\{\lambda_{\max}(\bm Q),1\}\), which is small enough to keep \(\bm M_{\delta}\) close to the exact multiplier matrix in the directions where \(\bm Q\) has curvature. We write
\begin{equation}
    (\overline{\bm M},\overline{\bm r})
    =
    \begin{cases}
        (\bm M,\bm r), & \bm Q\text{ nonsingular},\\
        (\bm M_{\delta},\bm r_{\delta}), & \bm Q\text{ singular},
    \end{cases}
\label{eq:proposal_coefficients}
\end{equation}
for whichever pair is used.

Before encoding, the multiplier QP is rescaled once more. The first step balanced the original coefficients, but forming \(\overline{\bm M}\) through \(\bm Q^{-1}\) can create new imbalances between multipliers. Ruiz equilibration corrects this by finding a positive diagonal matrix \(\bm D\) and a positive scalar \(\Gamma\). With \(\bm\lambda=\bm D\bm\mu\), the problem becomes
\begin{equation}
    \underset{\bm\mu\geq\bm0}{\operatorname{minimize}}
    \quad
    \frac{1}{2}\bm\mu^{\top}\bm M_s\bm\mu+\bm r_s^{\top}\bm\mu,
    \qquad
    \bm M_s=\Gamma\bm D\overline{\bm M}\bm D,
    \qquad
    \bm r_s=\Gamma\bm D\overline{\bm r}.
\label{eq:ruiz_scaled_qp}
\end{equation}
This step is safe for the same reason as the first. Because \(\bm D\) is positive and diagonal, \(\lambda_i=0\) exactly when \(\mu_i=0\), so the pattern of zero and nonzero multipliers, which is all we need, is unchanged. Ruiz equilibration is not required for correctness and does not always improve conditioning. Its measured effect is reported in Section~\ref{sec:experiments}, and the procedure is given in Appendix~\ref{app:preprocessing}.

The third step encodes each multiplier in binary. A multiplier is represented on a grid of \(2^B\) evenly spaced values between \(0\) and an upper limit \(U_i\), with spacing \(U_i/(2^B-1)\). The limit should be large enough to contain the multiplier's true value, but not so large that the spacing becomes too coarse to resolve it. Since the true value is unknown, it is estimated by treating each multiplier on its own. If all other multipliers are fixed at zero, \eqref{eq:ruiz_scaled_qp} reduces to minimizing \(\frac{1}{2}(M_s)_{ii}\mu_i^2+(r_s)_i\mu_i\) over \(\mu_i\geq0\), whose minimizer is
\begin{equation}
    \widehat{\mu}_i
    =
    \max\left\{0,-\frac{(r_s)_i}{\max\{(M_s)_{ii},\varepsilon_M\}}\right\},
\label{eq:coordinate_estimate}
\end{equation}
where \(\varepsilon_M>0\) avoids division by zero. The range is then set to
\begin{equation}
    U_i=3\max\left\{\widehat{\mu}_i,10^{-2}\widehat{\mu}_{\max}\right\},
    \qquad
    \widehat{\mu}_{\max}=\max\left\{1,\max_j\widehat{\mu}_j\right\}.
\label{eq:encoding_range}
\end{equation}
The factor of three was chosen empirically as a compromise. A smaller factor risks cutting off multipliers that the coordinate estimate underestimates, while a larger one coarsens the grid. With \(B=5\), it allows values up to three times the estimate at a resolution of about one tenth of the estimate. Each part of \eqref{eq:encoding_range} has a specific purpose. The estimate \(\widehat{\mu}_i\) ignores the interactions between multipliers, so the true value can be larger, and the factor of three leaves room for this. A constraint with \(\widehat{\mu}_i=0\) would otherwise get a zero range and could never become active, so the term \(10^{-2}\widehat{\mu}_{\max}\) gives every multiplier a small minimum range relative to the largest one. Finally, the floor of one in \(\widehat{\mu}_{\max}\) keeps this minimum range from shrinking to zero when all estimates are near zero. With \(B\) bits per multiplier, 
\begin{equation}
    \mu_i=\sum_{k=0}^{B-1}\frac{U_i}{2^B-1}2^kz_{ik},
    \qquad
    z_{ik}\in\{0,1\},
\label{eq:binary_encoding}
\end{equation}
or \(\bm\mu=\bm T\bm z\) with \(\bm z\in\{0,1\}^{m_rB}\). Substituting into \eqref{eq:ruiz_scaled_qp} gives the QUBO
\begin{equation}
    \underset{\bm z\in\{0,1\}^{m_rB}}{\operatorname{minimize}}
    \quad
    \frac{1}{2}\bm z^{\top}\bm T^{\top}\bm M_s\bm T\bm z
    +\left(\bm T^{\top}\bm r_s\right)^{\top}\bm z.
\label{eq:final_qubo}
\end{equation}
All bit weights in \eqref{eq:binary_encoding} are nonnegative, so every binary vector gives \(\bm\mu\geq\bm0\). The only constraint of \eqref{eq:ruiz_scaled_qp} is therefore satisfied automatically, and the QUBO needs no penalty term. Only a few bits are needed, because the QUBO only has to separate zero from nonzero multipliers. The exact values come later from \eqref{eq:bg_eqp}. The fourth step turns QUBO samples into candidate active sets. Each sample gives a vector \(\bm\mu\), and the indices with nonzero \(\mu_i\) form a candidate \(\mathcal W\). Many samples give the same candidate, so duplicates are merged and the candidates are ranked by their QUBO objective, with the most promising tried first. A candidate with more than \(\kappa=\min\{m_r,n\}\) indices cannot be correct in a nondegenerate solution, since at most \(n\) rows of \(\bm A\) can be linearly independent, so it is truncated to its \(\kappa\) largest multipliers. The empty set is always placed first, since it costs only one solve and catches the case where no constraint is active. The decoding rules are given in Appendix~\ref{app:recovery}.

The fifth step solves and certifies each candidate. For a candidate \(\mathcal W\), the system \eqref{eq:bg_eqp} is solved with the exact \(\bm Q\), even when the candidate came from the regularized coefficients. When \(\bm Q\) is nonsingular, this system can be made smaller by eliminating \(\bm x\),
\begin{equation}
    \bm M_{\mathcal W\mathcal W}\bm\lambda_{\mathcal W}=-\bm r_{\mathcal W},
    \qquad
    \bm x=-\bm Q^{-1}\left(\bm c+\bm A_{\mathcal W}^{\top}\bm\lambda_{\mathcal W}\right),
\label{eq:schur_recovery}
\end{equation}
which needs a solve of size \(|\mathcal W|\) instead of \(n+|\mathcal W|\). When \(\bm Q\) is singular, \eqref{eq:bg_eqp} is solved directly. This can still succeed, because the constraints in \(\mathcal W\) may fix the directions that \(\bm Q\) leaves free. The result is then checked against \eqref{eq:bg_kkt} using the exact data and all \(m\) constraints, including those removed in the first step. The check uses the row-normalized data of Step 1, not the regularized or Ruiz-scaled data, so neither affects the final answer. Multipliers are mapped back to original units as described in Appendix~\ref{app:recovery}. A candidate is accepted only if every residual is within tolerance. Since \eqref{eq:bg_kkt} is sufficient for global optimality, an accepted candidate is a certified global solution. Otherwise, the next candidate is tried. If no candidate passes, the algorithm reports that no certified solution was found, rather than returning an unverified answer. If the matrix in \eqref{eq:bg_eqp} is rank deficient, for example because rows of \(\bm A_{\mathcal W}\) are linearly dependent, a least-squares solution is used. If \(\bm x\) is unique but the multipliers are not, a nonnegative choice of \(\bm\lambda_{\mathcal W}\) satisfying stationarity is sought. In both cases, the result is accepted only if it passes the same KKT check, so these cases cannot lead to an incorrect solution. Details are given in Appendix~\ref{app:recovery}. Algorithm~\ref{alg:convex_qubo_qp} combines all these steps.

\begin{algorithm}[H]
\caption{QUBO-based active-set identification for a convex QP}
\label{alg:convex_qubo_qp}
\begin{algorithmic}[1]
\Require \(\bm Q\succeq\bm 0\), \(\bm c\), \(\bm A\), \(\bm b\) of
  \eqref{eq:original_qp}, with equalities removed as in
  Appendix~\ref{app:equality_reduction}; bits per multiplier \(B\);
  annealing reads \(R\) and sweeps \(S\); tolerance \(\varepsilon=10^{-7}\)
\Ensure certified solution \(\bm x^{\star}\), multipliers
  \(\bm\lambda^{\star}\), and active set \(\mathcal W\), or
  \textsc{uncertified}
\Statex
\State \textbf{Step 1 (rescale).} Scale \(\bm Q,\bm c\) and each row of
  \(\bm A,\bm b\)
  \Comment{\eqref{eq:objective_normalization}--\eqref{eq:constraint_normalization}}
\State Remove zero rows and dominated parallel rows, leaving \(m_r\) rows
\If{\(\bm Q\) is not positive semidefinite}
  \State \Return \textsc{unsupported}
\EndIf
\State \textbf{Step 2 (multiplier QP).} Form
  \((\overline{\bm M},\overline{\bm r})\), using \(\bm Q_{\delta}\) if
  \(\bm Q\) is singular
  \Comment{\eqref{eq:multiplier_based_qp}, \eqref{eq:tikhonov_proposal}}
\State Ruiz scaling gives \(\bm M_s\), \(\bm r_s\), and \(\bm D\)
  \Comment{\eqref{eq:ruiz_scaled_qp}}
\State \textbf{Step 3 (encode).} Set the ranges \(U_i\) and the
  encoding matrix \(\bm T\)
  \Comment{\eqref{eq:encoding_range}, \eqref{eq:binary_encoding}}
\State \(\bm H\gets\bm T^{\top}\bm M_s\bm T\), \quad
  \(\bm f\gets\bm T^{\top}\bm r_s\)
  \Comment{QUBO \eqref{eq:final_qubo}}
\State \textbf{Step 4 (sample and decode).}
  \(\mathcal Z\gets\textsc{SampleQUBO}(\bm H,\bm f;R,S)\)
\State \(\mathcal L\gets[\varnothing]\) followed by the supports of
  \(\bm\mu=\bm T\bm z\), \(\bm z\in\mathcal Z\), ranked by energy
  \Comment{at most \(\kappa=\min\{m_r,n\}\) indices each}
\State \textbf{Step 5 (recover and certify).}
\For{each candidate \(\mathcal W\in\mathcal L\)}
  \State Solve \eqref{eq:bg_eqp} with the exact \(\bm Q\) for
    \((\bm x,\bm\lambda_{\mathcal W})\)
    \Comment{\eqref{eq:schur_recovery} if \(\bm Q\) is nonsingular}
  \If{all KKT residuals \eqref{eq:app_residuals} are at most
    \(\varepsilon\) for all \(m\) original rows}
    \State \Return \((\bm x,\bm\lambda,\mathcal W)\)
      \Comment{certified global optimum}
  \EndIf
\EndFor
\State \Return \textsc{uncertified}
  \Comment{increase \(B\), \(R\), or \(S\)}
\end{algorithmic}
\end{algorithm}


\section{Extensions}
\label{sec:extension}

This section applies Algorithm~\ref{alg:convex_qubo_qp} to problems beyond the convex QP \eqref{eq:original_qp}. Sections~\ref{sec:dca_extension} and~\ref{sec:nlp_extension} treat nonconvex QPs and nonlinear programs, which are solved through a sequence of convex QPs. Sections~\ref{sec:svm_qubo} to~\ref{sec:huber_regression} treat three machine-learning models whose training problems are convex QPs. In these three sections, \(\bm x_i\) and \(\bm X\) denote data, and the parameters \(C\), \(\gamma\), and \(\eta\) define the model. They are not penalty weights in the QUBO.

\subsection{Nonconvex Quadratic Programs}
\label{sec:dca_extension}

When \(\bm Q\) in \eqref{eq:original_qp} is indefinite, the Lagrangian is not convex in \(\bm x\), and the multiplier QP \eqref{eq:multiplier_based_qp} no longer describes the problem. We therefore use the difference-of-convex algorithm (DCA)~\citep{tao1997convex}, which replaces the problem by a sequence of convex QPs. With the eigendecomposition \(\bm Q=\bm V\bm\Lambda\bm V^{\top}\) of Step 2, the matrix \(\bm Q\) is split as
\begin{equation}
    \bm Q=\bm Q_{+}-\bm Q_{-},
    \qquad
    \bm Q_{+}=\bm V\max\{\bm\Lambda,\bm 0\}\bm V^{\top},
    \qquad
    \bm Q_{-}=\bm V\max\{-\bm\Lambda,\bm 0\}\bm V^{\top},
\label{eq:dc_decomposition}
\end{equation}
where both parts are positive semidefinite. At iteration \(t\), the concave term \(-\tfrac12\bm x^{\top}\bm Q_{-}\bm x\) is replaced by its linearization at \(\bm x^{(t)}\), which gives 
\begin{equation} 
\begin{aligned}
\underset{\bm x}{\operatorname{minimize}}
\quad &
\frac{1}{2}\bm x^{\top}\bm Q_{+}\bm x
+\left(\bm c-\bm Q_{-}\bm x^{(t)}\right)^{\top}\bm x
\\
\text{subject to}
\quad &
\bm A\bm x\leq\bm b.
\end{aligned}
\label{eq:dca_subproblem}
\end{equation}
This is a convex QP of the form \eqref{eq:original_qp}, and it is solved by Algorithm~\ref{alg:convex_qubo_qp}. The matrix \(\bm Q_{+}\) is singular whenever \(\bm Q\) has a negative eigenvalue, and this case is handled by the regularization \eqref{eq:tikhonov_proposal}. If a subproblem cannot be certified, the run is stopped. The iteration terminates when
\begin{equation}
    \left\|\bm x^{(t+1)}-\bm x^{(t)}\right\|_{\infty}
    \leq
    \tau_{\mathrm{DCA}}
    \left(1+\left\|\bm x^{(t)}\right\|_{\infty}\right),
\label{eq:dca_termination}
\end{equation}
where \(\tau_{\mathrm{DCA}}>0\) is a tolerance. DCA converges to a stationary point that depends on where it starts, so it is run from several starting points.

The convex subproblems only locate a candidate. After convergence, the constraints active at the final iterate define \(\mathcal W\), the system \eqref{eq:bg_eqp} is solved with the original indefinite \(\bm Q\), and the result is checked against the KKT conditions \eqref{eq:bg_kkt}. For an indefinite \(\bm Q\), these conditions are necessary but not sufficient for a local minimum, so a second-order test is added. Let \(\mathcal W_{+}\subseteq\mathcal W\) contain the constraints whose multipliers exceed the tolerance, and let the columns of \(\bm N\) span the null space of \(\bm A_{\mathcal W_{+}}\). If 
\begin{equation}
    \bm N^{\top}\bm Q\bm N\succ\bm 0,
\label{eq:nonconvex_curvature_test}
\end{equation}
the point is a strict local minimum. A failed test does not prove that the point is a saddle, so in that case local minimality is reported as not established. Among the certified points from all starting points, the one with the lowest objective value is returned. The result is a certified KKT point, but not a certified global minimum.
 \subsection{Nonlinear Programs}
\label{sec:nlp_extension}

Consider the nonlinear program
\begin{equation}
\begin{aligned}
\underset{\bm x\in\mathbb{R}^{n}}{\operatorname{minimize}}
\quad & f(\bm x)
\\
\text{subject to}
\quad & \bm h(\bm x)=\bm 0,
\qquad \bm g(\bm x)\leq\bm 0,
\qquad \bm l\leq\bm x\leq\bm u,
\end{aligned}
\label{eq:nlp_problem}
\end{equation}
where \(f\), \(\bm h\), and \(\bm g\) are continuously differentiable. Sequential quadratic programming (SQP) solves \eqref{eq:nlp_problem} through a sequence of QPs~\citep{nocedal2006}. At the iterate \(\bm x^{(k)}\), the constraints are linearized and the objective is replaced by a quadratic model, which gives the subproblem for the step \(\bm p\)
\begin{equation}
\begin{aligned}
\underset{\bm p}{\operatorname{minimize}}
\quad &
\frac{1}{2}\bm p^{\top}\bm B_k\bm p
+\nabla f(\bm x^{(k)})^{\top}\bm p
\\
\text{subject to}
\quad &
\bm J_h(\bm x^{(k)})\bm p=-\bm h(\bm x^{(k)}),
\\
&
\bm J_g(\bm x^{(k)})\bm p\leq-\bm g(\bm x^{(k)}),
\\
&
\bm l-\bm x^{(k)}\leq\bm p\leq\bm u-\bm x^{(k)},
\end{aligned}
\label{eq:sqp_subproblem}
\end{equation}
where \(\bm J_h\) and \(\bm J_g\) are Jacobians and \(\bm B_k\) approximates the Hessian of the Lagrangian. The matrix \(\bm B_k\) is updated by the damped BFGS formula, which keeps it positive definite, so \eqref{eq:sqp_subproblem} is a convex QP. An exact Hessian can be used instead, after a shift that makes it positive semidefinite. The linearized inequalities and the bounds are stacked into a single system \(\bm A_k\bm p\leq\bm b_k\), and the linearized equalities are removed as in Appendix~\ref{app:equality_reduction}. Each subproblem then has the form \eqref{eq:original_qp} and is solved by Algorithm~\ref{alg:convex_qubo_qp}.

The iterate is updated as
\begin{equation}
    \bm x^{(k+1)}=\bm x^{(k)}+\alpha_k\bm p^{(k)},
\label{eq:sqp_update}
\end{equation}
where \(\alpha_k\in(0,1]\) is chosen by an Armijo backtracking line search on a scaled \(\ell_1\) merit function. This function balances the decrease in \(f\) against the violation of the constraints in \eqref{eq:nlp_problem}. The iteration terminates when the KKT residuals of \eqref{eq:nlp_problem}, evaluated with the original functions and derivatives, and the relative step length are below their tolerances. Since SQP is a local method, the result is a certified first-order stationary point, not a certified global minimum.

\subsection{Support Vector Classification}
\label{sec:svm_qubo}

Consider a training set \(\{(\bm x_i,y_i)\}_{i=1}^{N}\), where \(\bm x_i\in\mathbb{R}^{p}\) contains the standardized features of observation \(i\) and \(y_i\in\{-1,+1\}\) is its class label. The linear soft-margin SVM without a bias term solves
\begin{equation}
\begin{aligned}
\underset{\bm w,\bm\xi}{\operatorname{minimize}}
\quad &
\frac{1}{2}\lVert\bm w\rVert_2^2+C\sum_{i=1}^{N}\xi_i
\\
\text{subject to}
\quad &
y_i\bm w^{\top}\bm x_i\geq 1-\xi_i,
\qquad \xi_i\geq0,
\qquad i=1,\ldots,N.
\end{aligned}
\label{eq:svm_primal}
\end{equation}

The vector \(\bm w\) defines the separating hyperplane, \(\xi_i\) measures the margin violation of observation \(i\), and \(C>0\) balances margin width against violations. Let \(\bm X\in\mathbb{R}^{N\times p}\) contain \(\bm x_i^{\top}\) in row \(i\), and let \(\bm Y=\operatorname{diag}(\bm y)\). With \(\bm v=[\bm w^{\top},\bm\xi^{\top}]^{\top}\), problem \eqref{eq:svm_primal} has the form \eqref{eq:original_qp} with
\begin{equation}
    \bm Q_{\mathrm{svm}}=
    \begin{bmatrix}
        \bm I_p & \bm 0\\
        \bm 0 & \bm 0
    \end{bmatrix},
    \quad
    \bm c_{\mathrm{svm}}=
    \begin{bmatrix}
        \bm 0_p\\ C\mathbf 1_N
    \end{bmatrix},
    \quad
    \bm A_{\mathrm{svm}}=
    \begin{bmatrix}
        -\bm Y\bm X & -\bm I_N\\
        \bm 0 & -\bm I_N
    \end{bmatrix},
    \quad
    \bm b_{\mathrm{svm}}=
    \begin{bmatrix}
        -\mathbf 1_N\\ \bm 0_N
    \end{bmatrix}.
\label{eq:svm_qp_data}
\end{equation}

The lower-right block of \(\bm Q_{\mathrm{svm}}\) is zero because \(\bm\xi\) enters the objective linearly. Step 2 would therefore need the regularization \eqref{eq:tikhonov_proposal}. For this model, the multiplier QP can be derived exactly instead. Let \(\bm\alpha\geq\bm 0\) and \(\bm\pi\geq\bm 0\) be the multipliers of the margin and slack constraints. Stationarity with respect to \(\bm w\) and \(\bm\xi\) gives
\begin{equation}
    \bm w=\bm X^{\top}\bm Y\bm\alpha,
    \qquad
    \bm\alpha+\bm\pi=C\mathbf 1_N .
\label{eq:svm_stationarity}
\end{equation}
Since \(\bm\pi\geq\bm 0\), the second relation gives \(\bm\alpha\leq C\mathbf 1_N\), and \(\bm\pi\) can be eliminated. Substituting \eqref{eq:svm_stationarity} into the Lagrangian gives
\begin{equation}
\begin{aligned}
    \underset{\bm\alpha}{\operatorname{minimize}}
    \quad &
    \frac{1}{2}\bm\alpha^{\top}\bm H\bm\alpha-\mathbf 1_N^{\top}\bm\alpha
    \\
    \text{subject to}
    \quad &
    \bm 0\leq\bm\alpha\leq C\mathbf 1_N,
\end{aligned}
\qquad
\bm H=\bm Y\bm X\bm X^{\top}\bm Y.
\label{eq:svm_dual}
\end{equation}
The equality \(\bm y^{\top}\bm\alpha=0\) does not appear because the model has no bias term. A bias term would add the single equality \(\bm y^{\top}\bm\alpha=0\), which can be removed as in Appendix~\ref{app:equality_reduction} without a penalty term. Problem \eqref{eq:svm_dual} has \(N\) variables with known bounds, so the range \eqref{eq:encoding_range} is replaced by the exact range \(C\),
\begin{equation}
    \widehat{\alpha}_i
    =\frac{C}{2^B-1}\sum_{k=0}^{B-1}2^kz_{ik},
    \qquad z_{ik}\in\{0,1\}.
\label{eq:svm_binary_encoding}
\end{equation}
With \(\widehat{\bm\alpha}=\bm T\bm z\), the QUBO is
\begin{equation}
    \underset{\bm z\in\{0,1\}^{NB}}{\operatorname{minimize}}
    \quad
    \frac{1}{2}\bm z^{\top}\bm T^{\top}\bm H\bm T\bm z
    -\mathbf 1_N^{\top}\bm T\bm z.
\label{eq:svm_qubo}
\end{equation}

Each sample is decoded into three index sets, \(\mathcal I_0\) with \(\alpha_i=0\), \(\mathcal I_C\) with \(\alpha_i=C\), and \(\mathcal I_F\) with \(\alpha_i\) between the bounds. With \(\bm\alpha\) fixed on \(\mathcal I_0\) and \(\mathcal I_C\), stationarity of \eqref{eq:svm_dual} on \(\mathcal I_F\) gives the linear system
\begin{equation}
    \bm H_{\mathcal I_F\mathcal I_F}\bm\alpha_{\mathcal I_F}
    =\mathbf 1-C\,\bm H_{\mathcal I_F\mathcal I_C}\mathbf 1 .
\label{eq:svm_recovery}
\end{equation}
The candidate is accepted if \(\bm\alpha_{\mathcal I_F}\) lies in \([0,C]\) and the gradient \(\bm H\bm\alpha-\mathbf 1\) is nonnegative on \(\mathcal I_0\) and nonpositive on \(\mathcal I_C\). These are the KKT conditions of \eqref{eq:svm_dual}. The classifier is then \(\bm w=\bm X^{\top}\bm Y\bm\alpha\). The decoding thresholds are given in Appendix~\ref{app:recovery}.

For \(K>2\) classes, the one-versus-one strategy of~\citet{chang2011libsvm} trains one binary classifier for each pair of classes, which gives \(K(K-1)/2\) classifiers. Each classifier casts one vote, and an observation is assigned to the class with the most votes. The procedure is summarized in Algorithm~\ref{alg:svm_qubo}.
\begin{algorithm}[H]
\caption{QUBO training of a linear support vector classifier}
\label{alg:svm_qubo}
\begin{algorithmic}[1]
\Require training data \(\{(\bm x_i,y_i)\}_{i=1}^{N}\) with features
  \(\bm x_i\in\mathbb R^{p}\) and labels \(y_i\in\{-1,+1\}\); penalty
  \(C>0\); bits \(B\); annealing reads \(R\) and sweeps \(S\)
\Ensure certified weight vector \(\bm w\), or \textsc{uncertified}
\Statex
\State Standardize each feature with the training mean and standard
  deviation, and stack the rows \(\bm x_i^{\top}\) into \(\bm X\)
\State \(\bm Y\gets\operatorname{diag}(\bm y)\), \quad
  \(\bm H\gets\bm Y\bm X\bm X^{\top}\bm Y\)
  \Comment{dual \eqref{eq:svm_dual}}
\State Encode each \(\alpha_i\) on \([0,C]\) with \(B\) bits, giving
  \(\widehat{\bm\alpha}=\bm T\bm z\)
  \Comment{\eqref{eq:svm_binary_encoding}}
\State \(\mathcal Z\gets\textsc{SampleQUBO}\) of \eqref{eq:svm_qubo}
  with \(R\) reads and \(S\) sweeps
\State Decode each \(\bm z\in\mathcal Z\) into index sets
  \((\mathcal I_0,\mathcal I_F,\mathcal I_C)\), ranked by energy
\For{each partition \((\mathcal I_0,\mathcal I_F,\mathcal I_C)\)}
  \State Set \(\alpha_i=0\) on \(\mathcal I_0\) and \(\alpha_i=C\) on
    \(\mathcal I_C\), and solve \eqref{eq:svm_recovery} for
    \(\bm\alpha_{\mathcal I_F}\)
  \If{the KKT conditions of \eqref{eq:svm_dual} hold to the tolerance}
    \State \Return \(\bm w=\bm X^{\top}\bm Y\bm\alpha\)
      \Comment{support vectors: \(\alpha_i>0\)}
  \EndIf
\EndFor
\State \Return \textsc{uncertified}
\Statex
\Statex \textit{For \(K>2\) classes, train one classifier for each of
  the \(K(K-1)/2\) class pairs and predict by majority vote.}
\end{algorithmic}
\end{algorithm}

\subsection{Sparse Regression using Lasso}
\label{sec:lasso_regression}

Lasso is a linear regression method that also selects the relevant features. Given a design matrix \(\bm X\in\mathbb{R}^{N\times p}\) and responses \(\bm y\in\mathbb{R}^{N}\), it solves
\begin{equation}
    \underset{\bm\beta\in\mathbb{R}^{p}}{\operatorname{minimize}}
    \quad
    \frac{1}{2}\lVert\bm X\bm\beta-\bm y\rVert_2^2
    +\gamma\lVert\bm\beta\rVert_1,
    \qquad \gamma>0.
\label{eq:lasso_primal}
\end{equation}
The first term is the prediction error. The second term penalizes the magnitudes of the coefficients and sets the coefficients of irrelevant features exactly to zero, so \(\gamma\) controls the trade-off between error and sparsity.

Let \(\bm\alpha\) be the multiplier of the residual relation \(\bm r=\bm X\bm\beta-\bm y\). Minimizing the Lagrangian over \(\bm r\) gives \(\bm r=\bm\alpha\). The minimum over \(\bm\beta\) is finite only when \(|\bm x_{:j}^{\top}\bm\alpha|\leq\gamma\) for every feature \(j\), where \(\bm x_{:j}\) is column \(j\) of \(\bm X\). This gives the QP
\begin{equation}
\begin{aligned}
    \underset{\bm\alpha\in\mathbb{R}^{N}}{\operatorname{minimize}}
    \quad &
    \frac{1}{2}\bm\alpha^{\top}\bm\alpha+\bm y^{\top}\bm\alpha
    \\
    \text{subject to}
    \quad &
    \begin{bmatrix}
        \bm X^{\top}\\ -\bm X^{\top}
    \end{bmatrix}
    \bm\alpha\leq\gamma\mathbf 1_{2p},
\end{aligned}
\label{eq:lasso_dual}
\end{equation}
which has the form \eqref{eq:original_qp} with \(\bm Q=\bm I_N\), \(\bm c=\bm y\), and \(2p\) inequality constraints. Since \(\bm Q=\bm I_N\), Step 2 needs no regularization. The multiplier QP has one variable per constraint, so the QUBO has \(2pB\) variables for any number of observations \(N\). Algorithm~\ref{alg:convex_qubo_qp} is applied to \eqref{eq:lasso_dual} without a Lasso-specific encoding. Let \(\bm\mu^{+}\) and \(\bm\mu^{-}\) be the multipliers of the first and last \(p\) constraints. Stationarity of \eqref{eq:lasso_dual} gives
 \begin{equation}
    \bm\beta=\bm\mu^{-}-\bm\mu^{+}.
\label{eq:lasso_recovery}
\end{equation}
A coefficient \(\beta_j\) is nonzero only if one of the two constraints of feature \(j\) is active. The active set of \eqref{eq:lasso_dual} therefore identifies the selected features.
 
 \subsection{Robust Regression using the Huber Loss}
\label{sec:huber_regression}
Huber regression reduces the influence of observations with large errors. With \(\bm X\) and \(\bm y\) as in Section~\ref{sec:lasso_regression}, it uses the loss
\begin{equation}
    \ell_{\eta}(r)=
    \begin{cases}
        \frac{1}{2}r^2, & |r|\leq\eta,\\[1mm]
        \eta|r|-\frac{1}{2}\eta^2, & |r|>\eta,
    \end{cases}
\label{eq:huber_loss}
\end{equation}
where \(\eta>0\) sets the transition from quadratic to linear, and solves
\begin{equation}
    \underset{\bm\beta\in\mathbb{R}^{p}}{\operatorname{minimize}}
    \quad
    \sum_{i=1}^{N}\ell_{\eta}\left(y_i-\bm x_i^{\top}\bm\beta\right).
\label{eq:huber_primal}
\end{equation}
Small residuals are treated as in least squares, while the linear growth for large residuals limits the influence of outliers.

The loss can be written as \(\ell_{\eta}(r)=\max_{|a|\leq\eta}\{ar-\frac12a^2\}\). Substituting this into \eqref{eq:huber_primal} and minimizing over \(\bm\beta\) gives
\begin{equation}
\begin{aligned}
    \underset{\bm\alpha\in\mathbb{R}^{N}}{\operatorname{minimize}}
    \quad &
    \frac{1}{2}\bm\alpha^{\top}\bm\alpha-\bm y^{\top}\bm\alpha
    \\
    \text{subject to}
    \quad &
    \bm X^{\top}\bm\alpha=\bm 0,
    \qquad
    -\eta\mathbf 1_N\leq\bm\alpha\leq\eta\mathbf 1_N .
\end{aligned}
\label{eq:huber_dual}
\end{equation}
The \(p\) equality constraints are removed as in Appendix~\ref{app:equality_reduction}, which leaves a problem of the form \eqref{eq:original_qp} with \(2N\) inequality constraints. The multiplier of \(\bm X^{\top}\bm\alpha=\bm 0\) equals \(\bm\beta\). A value \(|\alpha_i|<\eta\) places observation \(i\) in the quadratic region of the loss, while \(|\alpha_i|=\eta\) means its residual is at least \(\eta\). The active bounds of \eqref{eq:huber_dual} therefore identify the observations treated as outliers. The procedure is summarized in Algorithm~\ref{alg:regression_qubo}.

\begin{algorithm}[H]
\caption{QUBO-based Lasso and Huber regression}
\label{alg:regression_qubo}
\begin{algorithmic}[1]
\Require training data \(\bm X\in\mathbb R^{N\times p}\) and
  \(\bm y\in\mathbb R^{N}\); model, either Lasso with parameter
  \(\gamma>0\) or Huber with threshold \(\eta>0\); bits \(B\)
\Ensure certified coefficients \(\bm\beta\), or \textsc{uncertified}
\Statex
\State Standardize the columns of \(\bm X\) and the response \(\bm y\)
  with training statistics
\If{Lasso}
  \State \(\bm Q\gets\bm I_N\), \(\bm c\gets\bm y\),
    \(\bm A\gets\begin{bmatrix}\bm X^{\top}\\-\bm X^{\top}\end{bmatrix}\),
    \(\bm b\gets\gamma\mathbf 1_{2p}\)
    \Comment{dual \eqref{eq:lasso_dual}, \(2p\) inequalities}
\ElsIf{Huber}
  \State \(\bm Q\gets\bm I_N\), \(\bm c\gets-\bm y\), equalities
    \(\bm X^{\top}\bm\alpha=\bm 0\),
    \(\bm A\gets\begin{bmatrix}\bm I_N\\-\bm I_N\end{bmatrix}\),
    \(\bm b\gets\eta\mathbf 1_{2N}\)
    \Comment{dual \eqref{eq:huber_dual}, \(2N\) inequalities}
\EndIf
\State Solve the QP with Algorithm~\ref{alg:convex_qubo_qp}
\If{certified}
  \If{Lasso}
    \State \(\bm\beta\gets\bm\mu^{-}-\bm\mu^{+}\)
      \Comment{\eqref{eq:lasso_recovery}, active set gives selected features}
  \ElsIf{Huber}
    \State \(\bm\beta\gets\) multiplier of \(\bm X^{\top}\bm\alpha=\bm 0\)
      \Comment{active bounds give the outliers}
  \EndIf
  \State \Return \(\bm\beta\); predict with \(\widehat{\bm y}=\bm X\bm\beta\)
    in standardized units
\EndIf
\State \Return \textsc{uncertified}
\end{algorithmic}
\end{algorithm}


\section{Numerical Experiments}
\label{sec:experiments}

\subsection{Convex QP Benchmark Problems}
\label{sec:convex_results}

\begin{figure}[H]
\centering
\includegraphics[width=\textwidth]{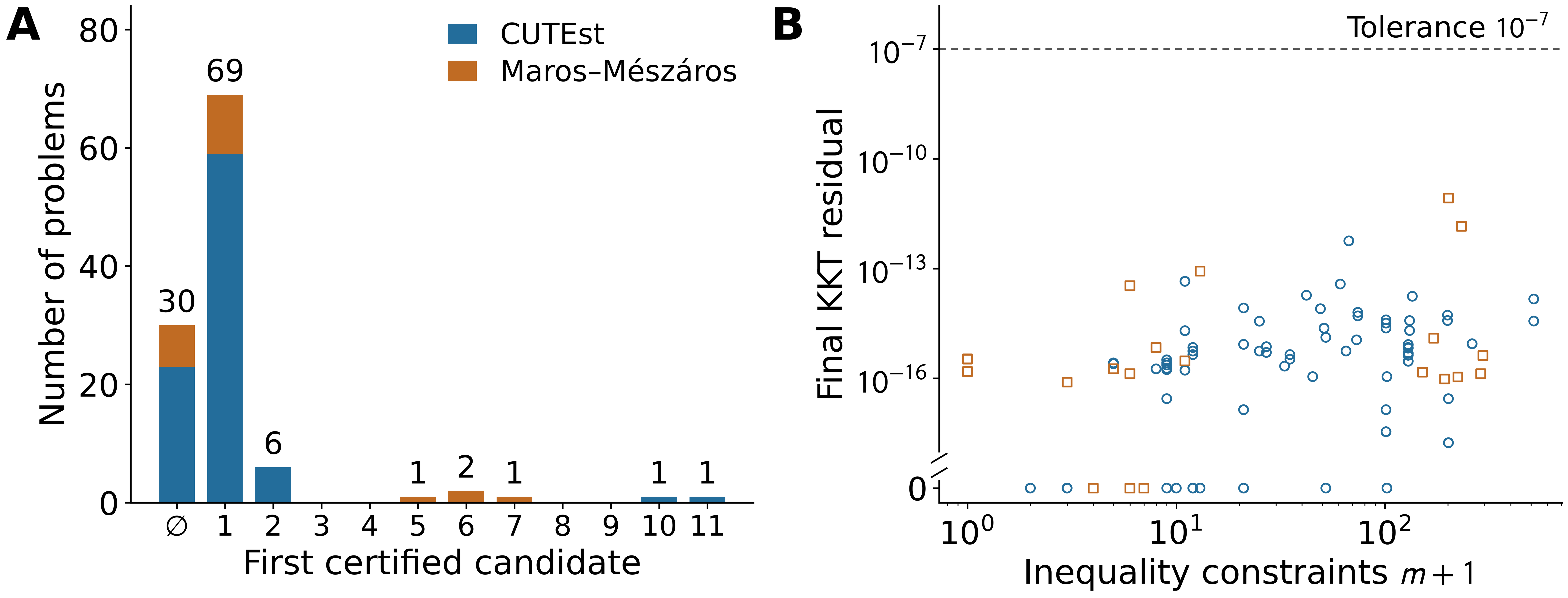}
\caption{Results on the 111 convex benchmark problems. \textbf{(A)}
Position of the first certified candidate, where \(\varnothing\) is the
empty set tried before any QUBO candidate. Only positions reached by at
least one problem are shown. \textbf{(B)} Final KKT residual against the
number of inequality constraints. Residuals that are exactly zero are
shown on the bottom row.}
\label{fig:convex_benchmark}
\end{figure}

The convex benchmark set contains 90 problems from CUTEst~\citep{gould2015cutest} and 21 problems from the Maros--M\'esz\'aros collection~\citep{maros1999repository}. Each QUBO was solved by simulated annealing with 320 reads and 200 sweeps from a single fixed seed, and the simulated annealing was performed with the \texttt{SimulatedAnnealingSampler} of the D-Wave Ocean software (\texttt{dwave-neal} 0.6.0 and \texttt{dwave-samplers} 1.8.0), which runs on a classical CPU. Figure~\ref{fig:convex_benchmark} refers to this run. All algorithm settings are listed in Table~\ref{tab:supp_settings} of the Appendix. The set includes problems with large active sets, such as \texttt{PRIMALC5}, with 282 active constraints out of 286, and the \texttt{TORSION*\_Q5} instances, with between 24 and 64 active constraints out of 128. It also includes problems with degenerate solutions, in which some constraints are active with zero multipliers, such as \texttt{CHENHARK}, \texttt{DEGDIAG}, \texttt{DEGTRID}, and \texttt{DEGENQP}. With the default bit depth \(B=5\), 98 of the 111 problems passed the KKT certificate. The remaining 13 problems were certified by increasing only the bit depth. \texttt{GOULDQP3\_K50} required \(B=7\), \texttt{DUAL1}, \texttt{DUAL2}, and \texttt{DUAL3} required \(B=11\), \(B=7\), and \(B=9\), respectively, and the nine \texttt{TORSION} problems with \(Q=5\) required \(B=8\). The largest final KKT residual over all 111 problems was \(8.40\times10^{-12}\), more than four orders of magnitude below the certification tolerance of \(10^{-7}\). Table~\ref{tab:representative-results} reports a representative subset, and the results for all 111 problems are given in Table~\ref{tab:complete-results} of the Appendix.

\begin{table}[H]
\centering
\small
\caption{Representative certified results for convex QPs from CUTEst and the Maros--M\'esz\'aros collection. Here, \(n\) is the number of variables, \(m\) is the number of inequality constraints, \(|\mathcal A^{\star}|\) is the number of inequalities active at the certified solution under the \(10^{-7}\) tolerance, \(B\) is the number of bits per multiplier, and \(\|\bm r_{\mathrm{KKT}}\|_{\infty}\) is the maximum normalized KKT residual.}
\label{tab:representative-results}
\begin{tabular}{lrrrrc}
\toprule
Problem & \(n\) & \(m\) & \(|\mathcal A^{\star}|\) & \(B\)
& \(\|\bm r_{\mathrm{KKT}}\|_{\infty}\) \\
\midrule
\multicolumn{6}{l}{\textit{CUTEst}} \\
\texttt{GRIDNETC\_L4}   & 180 & 60  & 8  & 5 & \(3.76\times10^{-14}\) \\
\texttt{GRIDNETA\_L4}   & 132 & 41  & 4  & 5 & \(1.86\times10^{-14}\) \\
\texttt{PENTDI\_N100}   & 100 & 100 & 98 & 5 & \(3.96\times10^{-15}\) \\
\texttt{AUG2DCQP\_10x3} & 73  & 73  & 7  & 5 & \(5.08\times10^{-15}\) \\
\texttt{DEGTRID\_N100}  & 101 & 101 & 1  & 5 & \(1.11\times10^{-16}\) \\
\texttt{STCQP2\_P8}     & 257 & 514 & 2  & 5 & \(3.66\times10^{-15}\) \\
\texttt{TORSION3\_Q5}   & 64  & 128 & 52 & 8 & \(4.3\times10^{-16}\) \\
\texttt{GOULDQP3\_K50}  & 99  & 198 & 26 & 7 & \(5.32\times10^{-15}\) \\
\midrule
\multicolumn{6}{l}{\textit{Maros--M\'esz\'aros}} \\
\texttt{LOTSCHD}        & 12  & 12  & 5   & 5  & \(8.53\times10^{-14}\) \\
\texttt{HS76}           & 4   & 7   & 2   & 5  & \(6.94\times10^{-16}\) \\
\texttt{DUAL1}          & 85  & 170 & 22  & 11 & \(1.25\times10^{-15}\) \\
\texttt{DUAL2}          & 96  & 192 & 4   & 7  & \(9.55\times10^{-17}\) \\
\texttt{DUAL3}          & 111 & 222 & 14  & 9  & \(1.09\times10^{-16}\) \\
\texttt{DUAL4}          & 75  & 150 & 13  & 5  & \(1.47\times10^{-16}\) \\
\texttt{DUALC1}         & 8   & 231 & 6   & 5  & \(1.4\times10^{-12}\) \\
\texttt{DUALC5}         & 8   & 293 & 3   & 5  & \(4.16\times10^{-16}\) \\
\texttt{PRIMALC5}       & 287 & 286 & 282 & 5  & \(1.3\times10^{-16}\) \\
\bottomrule
\end{tabular}
\end{table}

Figure~\ref{fig:convex_benchmark}A shows which candidate was certified first. For 30 problems, the empty candidate was already optimal, either because no constraint is active or because the active constraints have zero multipliers. These problems do not test the QUBO. Of the remaining 81 problems, the first QUBO candidate was certified in 69, and all were certified within the first 11 candidates. Figure~\ref{fig:convex_benchmark}B shows that the final residuals stay far below the tolerance at every problem size.

The 13 problems that failed at \(B=5\) were certified by increasing \(B\) alone. For \texttt{GOULDQP3\_K50}, the residual decreased from \(6.58\times10^{-5}\) at \(B=5\) to \(2.62\times10^{-5}\) at \(B=6\) and reached \(5.32\times10^{-15}\) at \(B=7\). The nine \texttt{TORSION*\_Q5} instances show how the required resolution depends on the size of the active set. All nine have 64 variables and 128 bound constraints, but their active sets range from 24 to 64 constraints. At \(B=5\), none was certified, and the best residual grew with the size of the active set. It was \(8.6\times10^{-4}\) for \texttt{TORSIONA} and \texttt{TORSIONB}, with 24 active constraints, \(2.5\times10^{-3}\) for \texttt{TORSION1} and \texttt{TORSION2}, with 32, and between \(1.1\times10^{-2}\) and \(1.5\times10^{-2}\) for the problems with 52 or 64. At \(B=8\), all nine were certified with residuals below \(10^{-15}\). A larger \(B\) refines the grid, and the active set is then identified without any other change to the algorithm.

Two ablations were run on the 81 problems where the empty candidate was not optimal. First, the QUBO samples were replaced by random bit strings with the same bit density, decoded and certified in the same way. Random bit strings certified 28 problems, all with at most 22 variables, whereas the QUBO samples certified all 81. The QUBO energy therefore guides the search, and the decoding rules alone do not explain the results. Second, the factor in \eqref{eq:encoding_range} was varied. Factors of 1.5, 2, 3, 5, and 10 certified 79, 78, 81, 72, and 66 problems, respectively (Table~\ref{tab:ablation}). Smaller factors cut off large multipliers, and larger factors make the grid too coarse, so the value of three balances range against resolution.

For comparison, the same 81 problems were also written as the usual penalty QUBO of the primal problem. Each variable was encoded with five bits on a box of twice the magnitude of the solution, each inequality received a five-bit slack variable, and the constraints entered as a quadratic penalty. Five penalty weights between \(10^{-1}\) and \(10^{3}\) times the largest objective coefficient were tried with the same annealing settings, and the best result was kept. Four problems could not be built, because they would need more than 1600 binary variables. Of the remaining 77, 15 gave no feasible sample at any penalty weight. The best feasible samples had a median relative objective gap of 13.7\%, only 12 problems were within 1\% of the optimum, and none was within 0.1\%. When the constraints that were nearly tight at these samples were passed to the same recovery and certificate, one problem was certified. The best penalty weight also varied over four orders of magnitude between problems. The multiplier QUBO, in contrast, certified all 81 problems without a penalty weight. Results for each problem, including projected gradient with different iteration budgets and the time of each step, are given in Table~\ref{tab:supp_baselines} of the Appendix.

\begin{table}[H]
\centering
\small
\caption{Ablation results on the 81 problems where the empty candidate
was not optimal. All variants use the same decoding, candidate list,
and certificate.}
\label{tab:ablation}
\begin{tabular}{lc}
\toprule
Variant & Certified problems \\
\midrule
QUBO samples, range factor 3 (default) & 81 \\
\midrule
\multicolumn{2}{l}{\textit{Candidate source}} \\
Random bit strings, same bit density & 28 \\
Random bit strings, equal probability & 28 \\
Penalty QUBO of the primal, best of five weights & 1 \\
\midrule
\multicolumn{2}{l}{\textit{Range factor in Equation~\eqref{eq:encoding_range}}} \\
1.5 & 79 \\
2   & 78 \\
5   & 72 \\
10  & 66 \\
\bottomrule
\end{tabular}
\end{table}

Ruiz equilibration was also removed while all other settings were kept. Most problems were certified by the same candidate, since they are already well scaled. However, \texttt{TWOD\_N2} and \texttt{GOULDQP3\_K50} could no longer be certified at any tested bit depth, \texttt{DUAL1} failed at \(B=11\), and four further problems needed a later candidate. Equilibration therefore has little effect on well-scaled problems but is needed for the poorly scaled ones.

The method also has limitations. Further convex problems from both collections were not certified at \(B=5\), mainly problems close to linear programs, such as \texttt{QAFIRO} and \texttt{QSHARE2B}, and problems such as \texttt{HS118} whose multipliers are much larger than the estimate \eqref{eq:coordinate_estimate}. To identify the cause, the ranges \(U_i\) were set from the true multipliers of \texttt{HS118} and \texttt{DUAL2}, computed by a separate solver. Both problems were then certified at \(B=5\) by the first or second QUBO candidate. The failures on these problems are therefore caused by the range estimate \eqref{eq:encoding_range}, not by the multiplier encoding itself. Also, the QUBO size depends on the number of inequality constraints. For problems with bounds on every variable, this number grows with the number of variables. Better estimates of the multiplier range are therefore the main direction for improving the method.
\subsection{Nonconvex Quadratic Programming Benchmarks}
\label{sec:nonconvex_cutest}

We evaluated the QUBO-assisted solver on nonconvex quadratic programs from CUTEst. The difference-of-convex algorithm (DCA) constructs a sequence of convex QP subproblems. Within each subproblem, the QUBO gives candidate active sets, and a classical KKT solve recovers the continuous candidate. At termination, we evaluate primal feasibility, dual feasibility, stationarity, and complementarity for the original nonconvex QP.

\begin{table}[htbp]
\centering
\small
\caption{First-order KKT residuals for representative DCA runs on
nonconvex CUTEst problems. Here \(n\) is the number of continuous
variables, \(m\) is the number of original inequalities, and
\(\lvert\mathcal W\rvert\) is the size of the reported active set.
QUBO size counts logical binary variables in the inner subproblem
after preprocessing, with five bits per retained inequality multiplier.
The final column gives the maximum normalized KKT residual at the
reported point.}
\label{tab:certified_nonconvex_results}
\begin{tabular}{lrrrrc}
\toprule
Problem & \(n\) & \(m\) & \(\lvert\mathcal W\rvert\) & QUBO size
& \(\lVert\bm r_{\mathrm{KKT}}\rVert_\infty\) \\
\midrule
\texttt{HS44}          &  4 & 10 &  4 &  50 & \(5.08\times10^{-17}\) \\
\texttt{BIGGSC4}       &  4 & 21 &  4 & 105 & \(7.77\times10^{-16}\) \\
\texttt{NCVXQP1\_N10}  & 10 & 20 &  5 &  90 & \(1.28\times10^{-14}\) \\
\texttt{NCVXQP2\_N10}  & 10 & 20 &  5 &  90 & \(6.58\times10^{-15}\) \\
\texttt{NCVXQP3\_N10}  & 10 & 20 &  6 &  90 & \(2.36\times10^{-15}\) \\
\texttt{NCVXQP5\_N10}  & 10 & 20 &  8 & 100 & \(1.92\times10^{-14}\) \\
\texttt{NCVXQP6\_N10}  & 10 & 20 &  8 & 100 & \(7.80\times10^{-15}\) \\
\texttt{NCVXQP7\_N10}  & 10 & 20 &  4 &  60 & \(1.19\times10^{-14}\) \\
\texttt{NCVXQP8\_N10}  & 10 & 20 &  4 &  60 & \(5.02\times10^{-15}\) \\
\texttt{NCVXQP9\_N10}  & 10 & 20 &  5 &  60 & \(1.73\times10^{-15}\) \\
\texttt{NCVXBQP2\_N10} & 10 & 20 & 10 & 100 & \(7.86\times10^{-17}\) \\
\texttt{STNQP1\_P4}    & 17 & 34 &  5 & 100 & \(2.66\times10^{-15}\) \\
\texttt{STNQP2\_P4}    & 17 & 34 &  4 &  90 & \(1.22\times10^{-15}\) \\
\bottomrule
\end{tabular}
\end{table}

Across the 13 reported points in Table~\ref{tab:certified_nonconvex_results}, the maximum normalized KKT residual ranged from \(5.08\times10^{-17}\) to \(1.92\times10^{-14}\). These residuals measure how closely the returned points satisfy the first-order conditions. Local minimality requires a separate check. For \texttt{HS44}, all three seeds reached a local minimum with objective \(-15\). For \texttt{BIGGSC4}, the run shown in the table reached a local minimum with objective \(-24.5\), while the other two seeds reached the same stationary point at \(-24.375\). At the latter point, arbitrarily small feasible moves can both increase and decrease the objective, establishing that it is a saddle. Thus, even on the same problem, DCA can reach stationary points with different local behavior.
\subsection{Model Predictive Control Cases}
\label{sec:mpc}
MPC solves a finite-horizon optimal control problem at every sampling instant and applies only the first input. For a linear model with quadratic stage costs and linear input and state limits, each solve is a convex QP of the form \eqref{eq:original_qp} after the states are eliminated or kept as variables with equality constraints. Constrained MPC suits the present approach because the active set changes only slowly from one sampling instant to the next, and because the optimal input is known to be piecewise affine in the initial state with one affine piece for each active set \citep{bemporad2002}. For a nonlinear model, the same structure appears inside each SQP iteration, where the QP subproblem is solved by Algorithm~\ref{alg:convex_qubo_qp}. Three control problems are considered, two linear and one nonlinear. Their sizes and results are collected in Table~\ref{tab:mpc_results}.

The first linear case is the constrained linear quadratic regulator of \citet{scokaert1998constrained}. The model is the Van de Vusse reactor, in which the reactions $A\rightarrow B\rightarrow C$ and $2A\rightarrow D$ take place in an isothermal CSTR, linearized at $x_s=(2.5,\,1.0)$ and $u_s=25$ and sampled with $h=0.002$. The published discrete matrices are
\begin{equation}
\bm A_d=\begin{bmatrix}0.95123&0\\0.08833&0.81873\end{bmatrix},\qquad
\bm B_d=\begin{bmatrix}-0.0048771\\-0.0020429\end{bmatrix},
\label{eq:vdv_model}
\end{equation}
with $\bm Q=\bm R=\bm I$, a Riccati terminal weight, the initial deviation $x_0=(0.5,\,0.1)$, and the output limit $x_{2,k}\le 0.12$. With the states eliminated at $N=7$, the problem has seven variables and seven inequalities. The certified active set contains the limit at prediction steps three to seven, and the objective $143.779$ agrees with the published value of $143.8$. All 21 closed-loop QPs (seven instants, three seeds) were certified. Random candidates with the same recovery budget certified none of them, and random candidates of the correct cardinality certified three. The horizon was then extended to $N=10$, $20$ and $40$. The optimum keeps the same five active rows, so the extensions add only inactive rows, and the QUBO candidate certified at every horizon.

\begin{figure}[H]
\centering
\includegraphics[width=\textwidth]{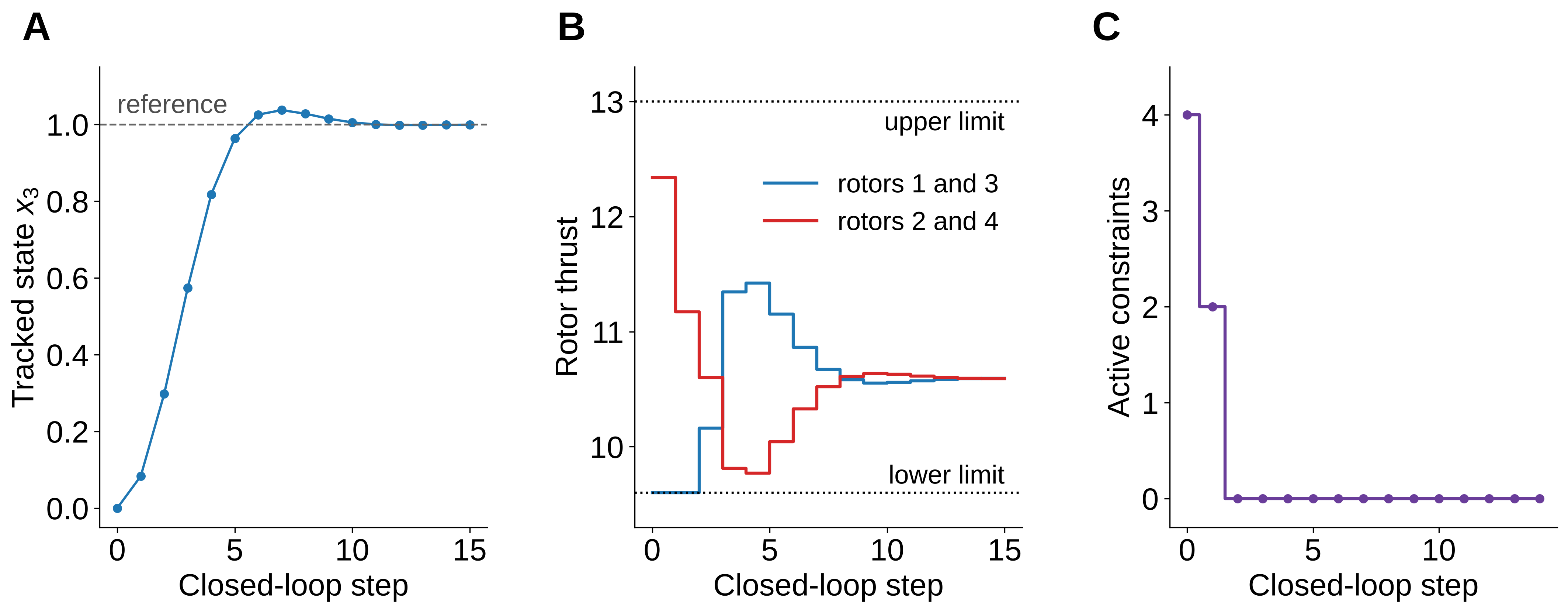}
\caption{Closed-loop quadcopter MPC. \textbf{(A)} Tracked state $x_3$ and its reference. \textbf{(B)} Rotor thrusts and their limits. \textbf{(C)} Number of active constraints in the certified solution at each step.}
\label{fig:mpc_quadcopter}
\end{figure}

The second linear case is the quadcopter MPC example distributed with OSQP \citep{stellato2020osqp}. The model has twelve states and four rotor inputs, the horizon is $N=10$, the rotor thrusts are bounded, two attitude angles are limited to $\pm\pi/6$, and one further state has a lower bound. With states and inputs kept as variables, the QP has 172 variables, 132 equalities and 135 inequalities. The controller was run in closed loop for fifteen sampling instants with three random seeds. All 45 QPs were certified, the certified active set matched the positive-multiplier support of a high-accuracy OSQP solution at every instant, and the largest objective difference was $2.1\times10^{-14}$. In the first two steps, rotors~1 and~3 sit on their lower thrust limit, which gives four and then two active constraints, and from the third step onward the active set is empty (Figure~\ref{fig:mpc_quadcopter}). The controller therefore passes through both constrained and unconstrained operation.

\begin{figure}[H]
\centering
\includegraphics[width=\textwidth]{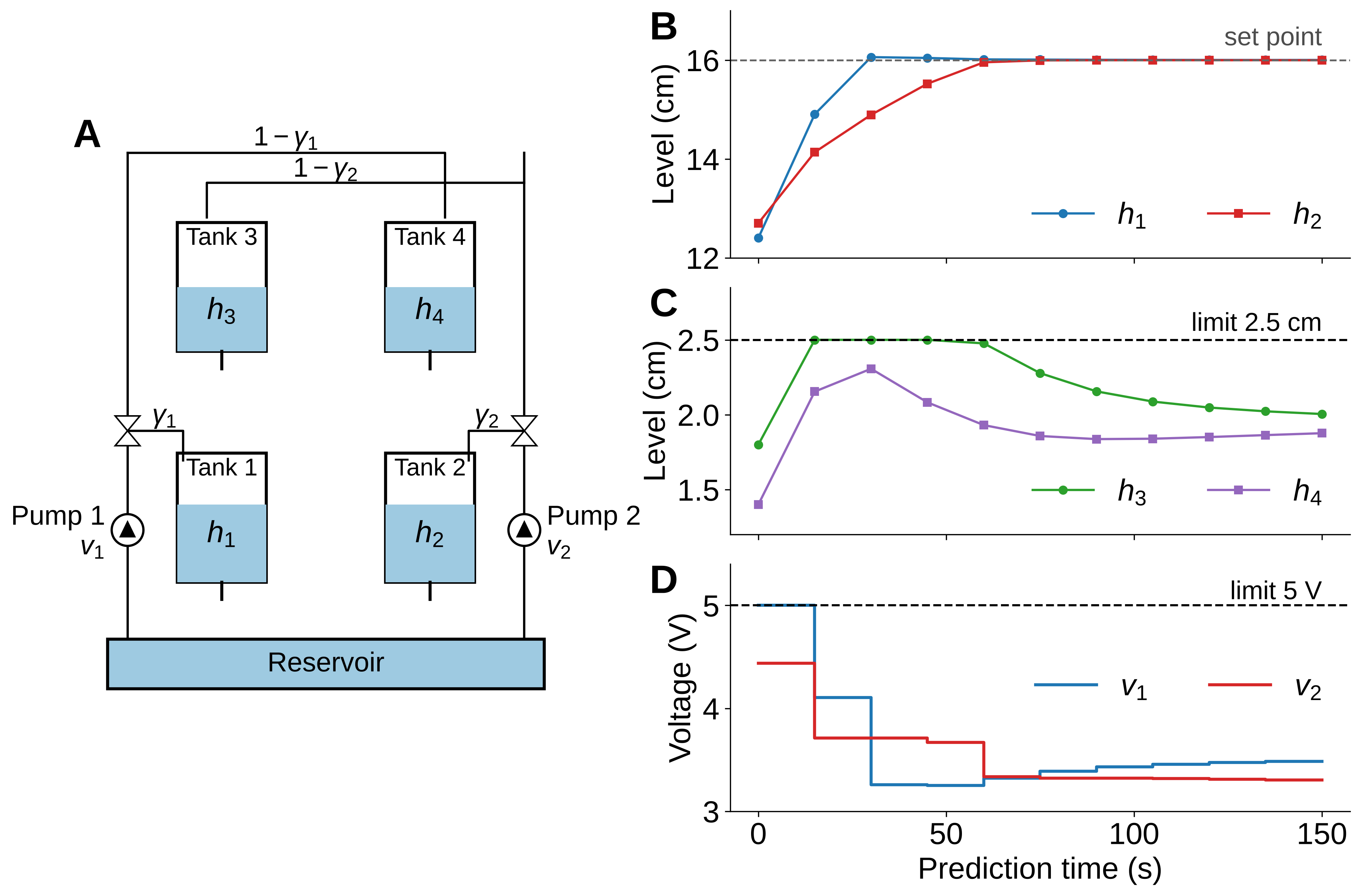}
\caption{Quadruple-tank MPC. \textbf{(A)} Process with two pumps, two three-way valves with flow splits $\gamma_1$ and $\gamma_2$, and four tanks. \textbf{(B)} Predicted levels of tanks 1 and 2 and the set point. \textbf{(C)} Predicted levels of tanks 3 and 4 and the 2.5~cm limit. \textbf{(D)} Pump voltages and the 5~V limit.}
\label{fig:mpc}
\end{figure}

The nonlinear case is the quadruple-tank process of \citet{johansson2000quadruple}. Two pumps feed four tanks in a crossed arrangement, and the levels follow
\begin{equation}
\begin{aligned}
\dot h_1&=\frac{-a_1\sqrt{2gh_1}+a_3\sqrt{2gh_3}+\gamma_1k_1v_1}{A_1}, &
\dot h_2&=\frac{-a_2\sqrt{2gh_2}+a_4\sqrt{2gh_4}+\gamma_2k_2v_2}{A_2},\\
\dot h_3&=\frac{-a_3\sqrt{2gh_3}+(1-\gamma_2)k_2v_2}{A_3}, &
\dot h_4&=\frac{-a_4\sqrt{2gh_4}+(1-\gamma_1)k_1v_1}{A_4},
\end{aligned}
\label{eq:quadtank}
\end{equation}
where $h_i$ are the tank levels, $v_1$ and $v_2$ are the pump voltages, and all parameters are those of the minimum-phase operating point in \citet{johansson2000quadruple}. The parameters and MPC settings are listed in Table~\ref{tab:supp_quadtank}. The square-root outflows make the dynamics nonlinear. Starting from the published operating point $h_0=(12.4,\,12.7,\,1.8,\,1.4)$~cm, the controller moves the lower levels to $h_1=h_2=16$~cm. The model is integrated with a fourth-order Runge--Kutta scheme over a sampling time of 15~s, the horizon is $N=10$, and the inputs are kept as decision variables. The constraints are $0\le v_i\le 5$~V and the upper-tank limits $h_3,h_4\le 2.5$~cm, which give twenty variables and sixty inequality rows. SQP converged in 23 iterations with all 23 QP subproblems certified, and the objective agreed with an SLSQP reference to $3\times10^{-14}$. At the solution, one pump voltage is at its upper limit and the level of tank~3 is on its 2.5~cm limit at three prediction steps (Figure~\ref{fig:mpc}).

\begin{table}[H]
\centering
\caption{MPC test cases. Rows give the number of decision variables $n$, equality and inequality constraints, the largest number of active constraints at a solution, and the number of certified solves. For the nonlinear case the solves are SQP iterations and every QP subproblem was certified.}
\label{tab:mpc_results}
\small
\begin{tabular}{llrrrrc}
\hline
Case & Model & $n$ & Eq. & Ineq. & Active & Certified \\
\hline
Van de Vusse, $N=7$ & linear & 7 & 0 & 7 & 5 & 21/21 \\
Quadcopter, $N=10$ & linear & 172 & 132 & 135 & 4 & 45/45 \\
Quadruple tank, $N=10$ & nonlinear & 20 & 0 & 60 & 4 & 23 QPs \\
\hline
\end{tabular}
\end{table}

\subsection{Lasso and Huber Regression Test Case}
\label{sec:regression_results}

\begin{figure}[H]
\centering
\includegraphics[width=\textwidth]{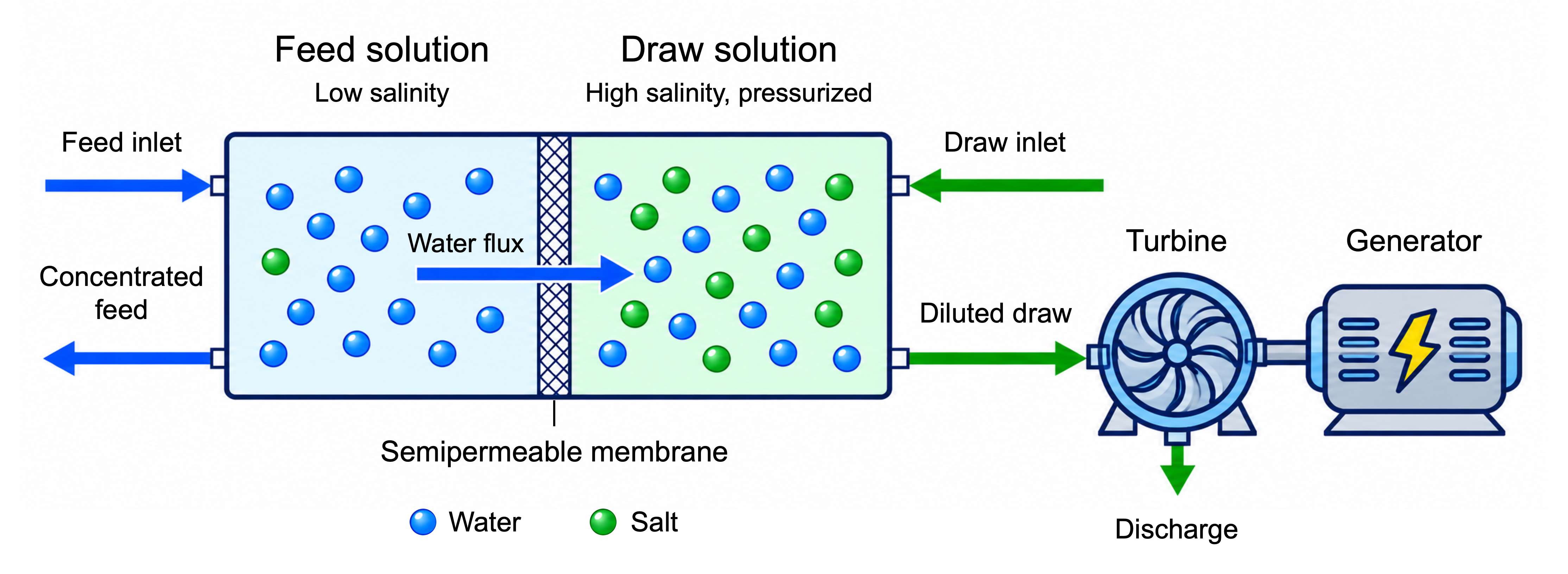}
\caption{Pressure-retarded osmosis. Water permeates from the
low-salinity feed through a semipermeable membrane into the pressurized
draw solution, and the diluted draw drives a turbine.}
\label{fig:pro_schematic}
\end{figure}

Pressure-retarded osmosis (PRO) generates power from the difference in salinity between two solutions. Water permeates through a semipermeable membrane from a low-salinity feed into a pressurized, high-salinity draw solution, and the diluted draw drives a turbine (Figure~\ref{fig:pro_schematic}). The power density depends on the membrane properties and the operating conditions, and predicting it from these variables is the regression task considered here.

The data were taken from the supplementary material of \citet{RathEtAl2022PRO}. After one exact duplicate was removed, they contain 339 observations, split at random into 271 training and 68 test observations. The response is the power density, and the eight features are membrane thickness, water permeability, structural parameter, salt rejection, draw-solution concentration, draw and feed flow rates, and applied pressure difference. All variables were standardized with statistics of the training data, and errors are reported in the original units. Since the split is random, measurements of the same membrane family can appear in both sets, so the test results illustrate the models rather than predict performance on new membranes.

\begin{figure}[H]
\centering
\includegraphics[width=\textwidth]{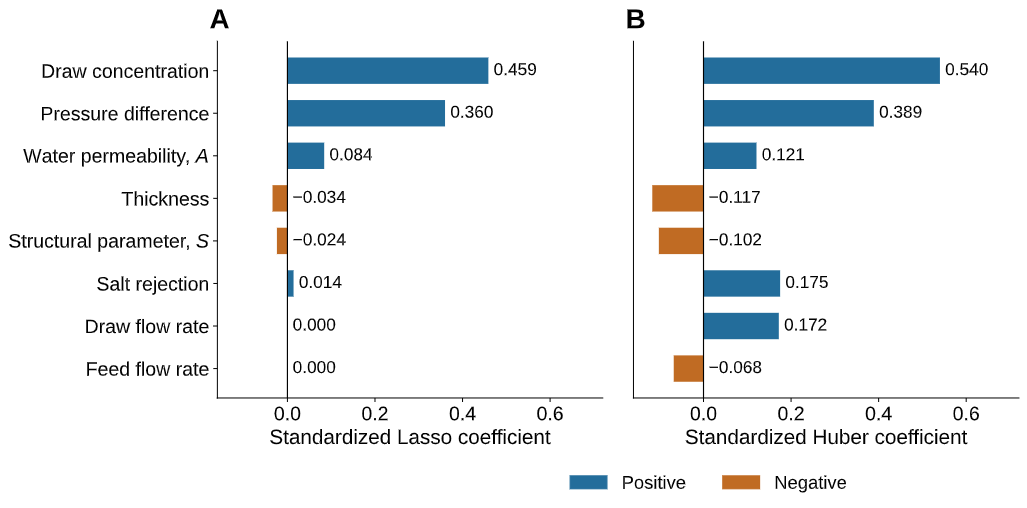}
\caption{Standardized coefficients for PRO power-density prediction.
\textbf{(A)} Lasso. \textbf{(B)} Huber regression. Lasso sets the draw and
feed flow coefficients to zero, whereas Huber regression keeps all
eight.}
\label{fig:membrane-coefficients}
\end{figure}

For Lasso, the parameter \(\gamma\) in \eqref{eq:lasso_primal} was chosen by five-fold cross-validation on the training data with the one-standard-error rule, giving \(\gamma=25.7\). The dual QP \eqref{eq:lasso_dual} has 271 variables and 16 inequality constraints, two for each feature, so the QUBO has 80 binary variables (Table~\ref{tab:membrane-regression}). All six annealing seeds gave a certified solution, each from the first QUBO candidate. Six of the 16 constraints are active, one for each nonzero coefficient, so the active set identifies the selected features. The draw and feed flow rates were set to zero, and draw concentration and pressure difference had the largest coefficients, 0.459 and 0.360 (Figure~\ref{fig:membrane-coefficients}A). On the test data, the model achieved an MAE of \(3.355~\mathrm{W\,m^{-2}}\), an RMSE of \(4.808~\mathrm{W\,m^{-2}}\), and \(R^2=0.704\).

For Huber regression, the threshold in \eqref{eq:huber_loss} was set to \(\eta=1.35\), with the response standardized by its training standard deviation. The dual QP \eqref{eq:huber_dual} has 271 variables, 8 equality constraints, which are removed as in Appendix~\ref{app:equality_reduction}, and 542 bound constraints, two for each observation. The QUBO therefore has 2710 binary variables. Its size grows with the number of observations, whereas the Lasso QUBO grows with the number of features. All six seeds gave a certified solution. Six of the 542 bounds are active, which identifies the six training observations, or 2.2\%, treated as outliers. On the test data, Huber regression achieved an MAE of \(3.205~\mathrm{W\,m^{-2}}\), an RMSE of \(4.086~\mathrm{W\,m^{-2}}\), and \(R^2=0.786\). Compared with Lasso, it reduced the MAE by 4.5\% and the RMSE by 15.0\%. Unpenalized least squares on the same split gave an MAE of 3.237~$\mathrm{W\,m^{-2}}$ and an RMSE of 4.133~$\mathrm{W\,m^{-2}}$, so most of this difference comes from the shrinkage of the Lasso coefficients, and the robust loss improves on least squares by about 1\%. Huber regression kept nonzero coefficients for all eight features, since it has no sparsity penalty, and draw concentration and pressure difference again had the largest coefficients (Figure~\ref{fig:membrane-coefficients}B).

\begin{table}[H]
\centering
\small
\caption{Test performance and certification results for PRO
power-density prediction. The QP size is given as (variables, equality
constraints, inequality constraints), and MAE and RMSE are in
\(\mathrm{W\,m^{-2}}\).}
\label{tab:membrane-regression}
\begin{tabular}{lcccccc}
\toprule
Model & QP size & QUBO variables & Certified & MAE & RMSE & \(R^2\) \\
\midrule
Lasso & \((271,0,16)\)  & 80   & 6/6 & 3.355 & 4.808 & 0.704 \\
Huber & \((271,8,542)\) & 2710 & 6/6 & 3.205 & 4.086 & 0.786 \\
\bottomrule
\end{tabular}
\end{table}

Every certified solution had the same active set as the OSQP reference, the largest normalized KKT residual was below \(7\times10^{-15}\), and the largest objective difference from OSQP was below \(3\times10^{-13}\). The two random baselines of Section~\ref{sec:svm_results} did not certify any of their six runs for either model. The differences between the two models therefore come from their formulations and not from inaccurate solutions.
\subsection{Support Vector Classification Results}
\label{sec:svm_results}

The SVM extension of Section~\ref{sec:svm_qubo} was tested on the Iris dataset~\citep{fisher1936iris} and on transformer dissolved-gas data~\citep{illias2018transformer}. Each QUBO sample was decoded into the three index sets of Section~\ref{sec:svm_qubo}, the free multipliers were recovered from \eqref{eq:svm_recovery}, and the result was accepted only if it passed the KKT certificate. Since \eqref{eq:svm_dual} is convex, the certificate establishes optimality on its own. As an independent check, the solutions were compared with OSQP~\citep{stellato2020osqp}, run with polishing enabled and tolerances of \(10^{-10}\). Two random baselines were evaluated with the same recovery and certification steps and the same number of attempts. The uniform baseline assigns each multiplier to one of the three index sets at random. The cardinality-matched baseline keeps the set sizes of a QUBO candidate but assigns the observations at random.

The Iris dataset contains 150 flowers of three species, Setosa, Versicolor, and Virginica, each described by four measurements. Setosa is well separated from the other two species, whereas Versicolor and Virginica overlap. A stratified 80/20 split gave 120 training and 30 test observations, and three binary classifiers were trained with the one-versus-one strategy. Each pairwise problem has 80 multipliers, so with \(B=5\) the QUBO has 400 binary variables. Five-fold cross-validation over \(C\in\{0.01,0.03,0.1,0.3,1\}\) gave the same balanced accuracy of \(97.5\%\) for \(C=0.03\) and \(C=1\), and the smaller value was selected by a tie-breaking rule fixed in advance. Each QUBO was solved with six seeds, using 320 reads and 500 sweeps.

\begin{figure}[H]
\centering
\includegraphics[width=\textwidth]{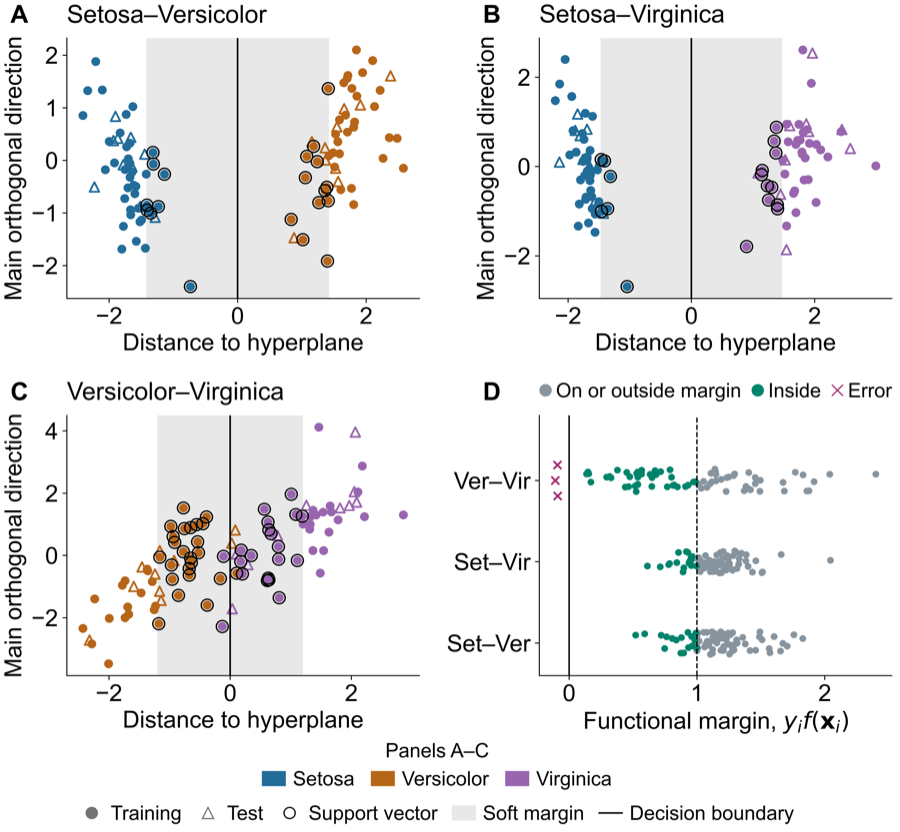}
\caption{Certified one-versus-one SVMs for the Iris dataset.
\textbf{(A--C)} Classifiers for the three class pairs. The horizontal axis
is the signed distance \(\bm w^{\top}\bm x/\|\bm w\|\) to the
hyperplane, and the vertical axis is used for display only. Black rings
mark support vectors, and the gray band is the soft margin.
\textbf{(D)} Functional margins \(y_i f(\bm x_i)\) of the training
samples, where \(f(\bm x)=\bm w^{\top}\bm x\). Negative values are
training errors.}
\label{fig:iris-multiclass}
\end{figure}

All 18 pairwise runs were certified, giving six certified multiclass models (Table~\ref{tab:iris-pairwise-results}). The maximum KKT residual was \(1.09\times10^{-16}\), and the maximum objective difference from OSQP was \(5.55\times10^{-17}\). The certified classifiers and OSQP gave identical test predictions, with a test accuracy of \(93.3\%\). Neither random baseline produced a certified multiclass model. Figure~\ref{fig:iris-multiclass} shows the three classifiers. The small value \(C=0.03\) places several training points inside the margin even for the separable Setosa pairs, which gives 20 and 18 support vectors. The overlapping Versicolor--Virginica pair has 45 support vectors and three training errors, which explains its lower test accuracy.

\begin{table}[htbp]
\centering
\small
\caption{Certified pairwise SVM results for the Iris dataset.}
\label{tab:iris-pairwise-results}
\begin{tabular}{lrrrr}
\toprule
Class pair & Train & Test & Support vectors & Test accuracy \\
\midrule
Setosa--Versicolor    & 80  & 20 & 20 & \(100\%\)  \\
Setosa--Virginica     & 80  & 20 & 18 & \(100\%\)  \\
Versicolor--Virginica & 80  & 20 & 45 & \(90\%\)   \\
\midrule
Multiclass            & 120 & 30 & -- & \(93.3\%\) \\
\bottomrule
\end{tabular}
\end{table}

\begin{figure}[H]
\centering
\includegraphics[width=\textwidth]{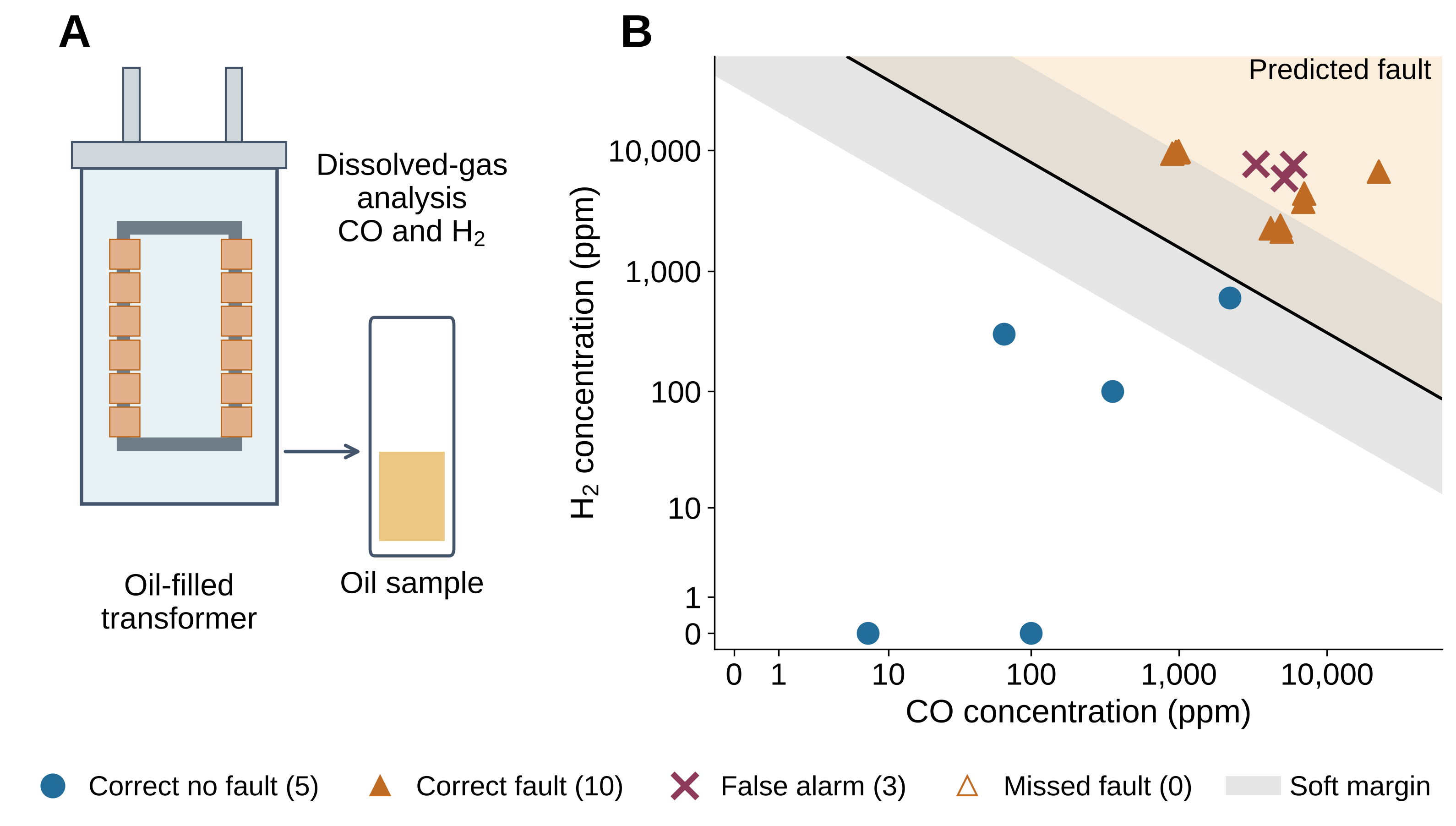}
\caption{Transformer fault detection. \textbf{(A)} Illustrated diagram of
dissolved-gas analysis of an oil sample. \textbf{(B)} Certified classifier
for Fold~3 on \(\log(1+x)\) axes, where the linear boundary appears
straight. The gray band is the soft margin.}
\label{fig:transformer-fold4}
\end{figure}

The second study applies the method to fault detection in oil-filled transformers, where gases dissolved in the oil indicate developing faults (Figure~\ref{fig:transformer-fold4}A). Carbon monoxide (CO) and hydrogen (H\(_2\)) were used as features because the source study ranked them highest. The data contain 200 records, but records in the same measurement family differ only in C\(_2\)H\(_2\), so they give only 92 distinct pairs of CO and H\(_2\) concentrations, and no pair carries both labels. One record was kept for each pair, which leaves 50 fault and 42 no-fault points. Each concentration was transformed by \(\log(1+x)\) and standardized within each fold, and five-fold stratified cross-validation was used. The parameter was fixed at \(C=0.3\) before any QUBO was solved, since tuning it on the same folds would require a nested cross-validation to avoid an optimistic estimate. Repeating the cross-validation over \(C\in\{0.01,0.03,0.1,0.3,0.5,1\}\) changed the pooled balanced accuracy by at most 1.1 percentage points (Table~\ref{tab:supp_svm_c}). The training problems have 73 or 74 multipliers, giving QUBOs of 365 or 370 binary variables. Each fold was solved with three seeds, using 320 reads and 500 sweeps.

All 15 QUBO runs were certified, whereas neither random baseline certified any of its 15 runs (Table~\ref{tab:transformer-svm-results}). Every OSQP reference solve returned the status \texttt{solved}, every certified classifier gave the same predictions as OSQP, and the largest objective difference was \(3.6\times10^{-15}\). Since every seed was certified in every fold, the certified classifiers cover all 92 points. They detected 49 of 50 faults and 26 of 42 no-fault points, for a pooled balanced accuracy of \(80.0\%\). Most errors are therefore false alarms. One likely cause is that the model has no bias term, so the boundary passes through the mean of the standardized data and cannot shift toward the fault class. For fault detection, a false alarm is the less costly error. Figure~\ref{fig:transformer-fold4}B shows the classifier for Fold~3, whose balanced accuracy equals the median over the five folds.

\begin{table}[H]
\centering
\small
\caption{Cross-validation results for transformer fault detection on the
92 distinct points.}
\label{tab:transformer-svm-results}
\begin{tabular}{crrrr}
\toprule
Fold & Train/validation & QUBO variables & Balanced accuracy
& Certified seeds \\
\midrule
1 & 73/19 & 365 & \(67.22\%\) & 3/3 \\
2 & 73/19 & 365 & \(77.78\%\) & 3/3 \\
3 & 74/18 & 370 & \(81.25\%\) & 3/3 \\
4 & 74/18 & 370 & \(81.25\%\) & 3/3 \\
5 & 74/18 & 370 & \(93.75\%\) & 3/3 \\
\midrule
Pooled & -- & -- & \(79.95\%\) & 15/15 \\
\bottomrule
\end{tabular}
\end{table}

\begin{figure}[H]
\centering
\includegraphics[width=0.6\textwidth]{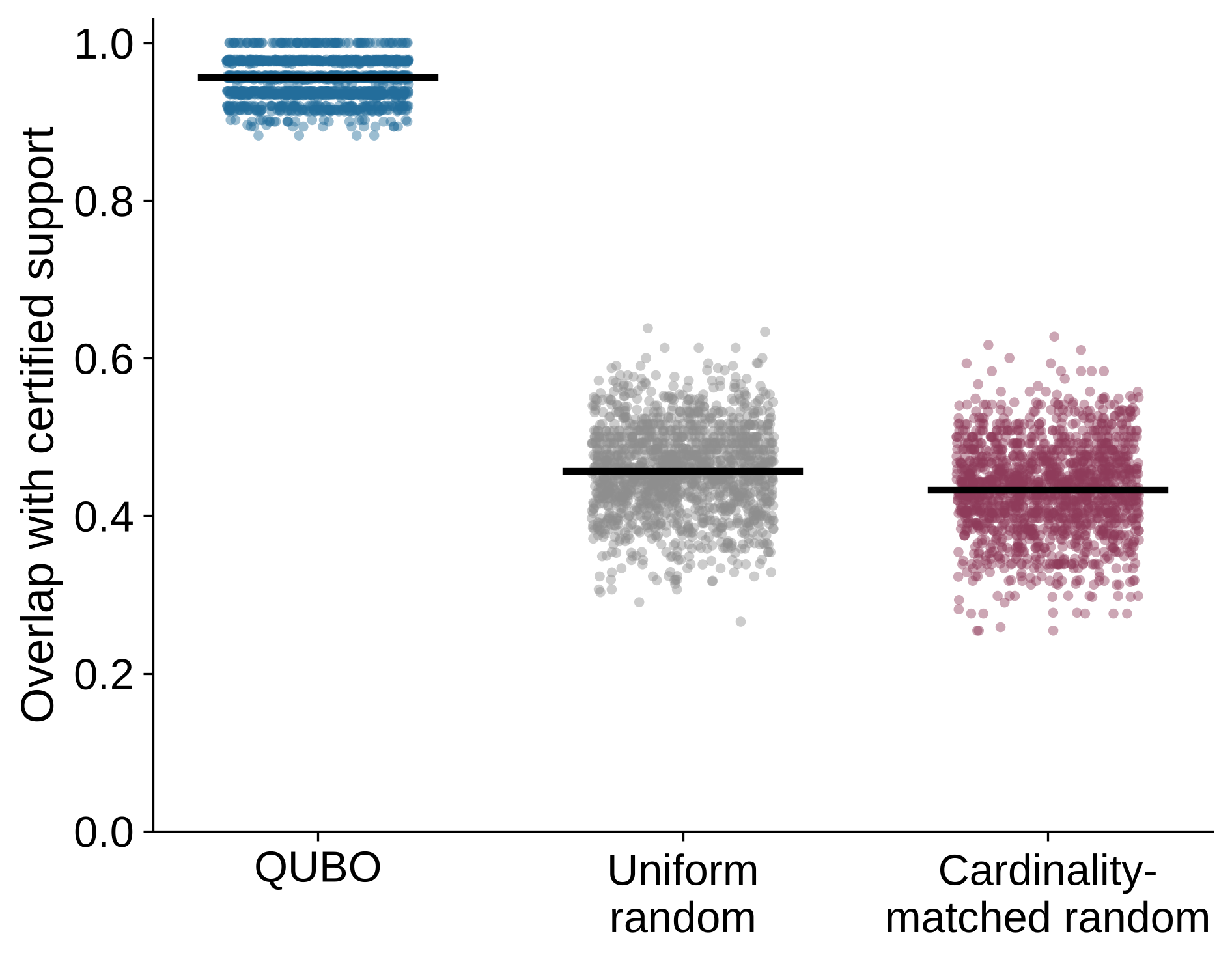}
\caption{Evidence that the QUBO identifies the support. Support overlap
\(|\mathcal W\cap\mathcal W^{\star}|/|\mathcal W\cup\mathcal W^{\star}|\)
of QUBO and random candidates with the certified support, pooled over all
five folds and three seeds. Black bars mark the medians.}
\label{fig:svm-qubo-evidence}
\end{figure}

Certification shows that the recovered solutions are correct, but not that the QUBO was responsible for finding them. Figure~\ref{fig:svm-qubo-evidence} compares the candidate supports with the certified support over all folds and seeds. The QUBO candidates have a median overlap of 0.96, while the random baselines stay near the overlap expected by chance, with medians of 0.46 and 0.43. This chance level grows with the size of the true support, which is why the uniform baseline, whose candidates contain about two thirds of the observations, scores slightly higher than the cardinality-matched one.

\section{Conclusions}
\label{sec:conclusion}
\noindent We presented a penalty-free QUBO framework for constrained continuous optimization that exploits the underlying discrete structure of active sets. Equality constraints are eliminated through null-space reduction, while binary encoding of nonnegative inequality multipliers identifies candidate active sets. The corresponding primal and dual solutions are recovered by solving classical KKT systems, avoiding primal variable discretization and constraint-violation penalties. Ruiz equilibration improves numerical conditioning, while Tikhonov regularization enables active-set identification for singular reduced systems without altering the original recovery problem. The framework was evaluated on QP benchmarks, nonconvex QPs, machine learning problems, and model predictive control of a reactor, a quadcopter, and a quadruple-tank process. The recovered solutions agreed with independent classical references, while comparisons with randomly generated active sets under the same computational budget demonstrated the effectiveness of QUBO-guided active-set identification. KKT verification certifies global optimality for convex QPs and first-order stationarity for nonconvex QPs and NLPs. 
 
 By exploiting the intrinsic discrete structure of constrained continuous optimization, active-set-based approaches offer a promising pathway toward scalable, accurate, and certifiable quantum optimization, potentially reducing qubit requirements, eliminating penalty parameter tuning, and enabling an effective division of computational tasks between quantum and classical computers. These advantages are particularly compelling when the number of inequality constraints is substantially smaller than the number of primal variables. We observe that the bit depth of the QUBO does not limit the accuracy of the final solution, because the binary variables determine only which multipliers are positive, and the continuous recovery determines their values. The QUBO size, therefore, depends on the number of inequality constraints rather than on the number of variables. 
 
 Moving forward, problems with many inequalities still produce large, dense QUBOs, and recovery succeeds only when a correct active set appears among the candidates. Degeneracy, ill-conditioning, and singular reduced Hessians also remain a challenge. In our numerical experiments, we used classical simulated annealing, which does not demonstrate a quantum speedup. Although neither classical nor quantum annealing alone guarantees optimality, the KKT-based certification ensures that only candidates satisfying the optimality conditions are accepted. Thus, the annealer influences the efficiency of active-set identification rather than the validity of the certified solution. Simulated annealing was the computational bottleneck on classical hardware, motivating the exploration of dedicated annealing hardware to accelerate the discrete search. Future work will focus on implementation on quantum hardware, adaptive multiplier encoding, improved handling of degenerate and singular systems, and extensions to large-scale and nonlinear optimization problems.

\section*{Declaration of competing interest}
The authors declare that they have no known competing financial interests or personal relationships that could have appeared to influence the work reported in this paper.

\section*{Data availability}
The benchmark problems are publicly available from the CUTEst and Maros--M\'esz\'aros collections. The code and data used in this study will be made available on request.

\section*{Acknowledgements} 
M.M.F.H. gratefully acknowledges support from the ACS PRF New Directions Award 67330-ND9 and the Supplement for the NSF CAREER award CBET-1943479. Part of the research was conducted with the computing resources provided by Texas A\&M High Performance Research Computing.

\end{sloppypar}

\bibliographystyle{unsrtnat}
\bibliography{References}

\clearpage
\appendix
\setcounter{section}{0}\setcounter{table}{0}\setcounter{figure}{0}\setcounter{equation}{0}
\renewcommand{\thesection}{\Alph{section}}
\renewcommand{\theequation}{\thesection.\arabic{equation}}
\renewcommand{\thetable}{\thesection.\arabic{table}}
\renewcommand{\thefigure}{\thesection.\arabic{figure}}
\renewcommand{\theHsection}{app.\Alph{section}}
\renewcommand{\theHequation}{app.\thesection.\arabic{equation}}
\renewcommand{\theHtable}{app.\thesection.\arabic{table}}
\renewcommand{\theHfigure}{app.\thesection.\arabic{figure}}
\pretocmd{\section}{\setcounter{equation}{0}\setcounter{table}{0}\setcounter{figure}{0}}{}{}
\begin{center}
{\Large\bfseries Appendix}
\end{center}

\section{Equality Constraints}
\label{app:equality_reduction}

Consider a convex QP with both inequality and equality constraints,
\begin{equation}
\underset{\hat{\bm x}}{\operatorname{minimize}}\quad
\frac12\hat{\bm x}^{\top}\hat{\bm Q}\hat{\bm x}+\hat{\bm c}^{\top}\hat{\bm x}
\qquad\text{subject to}\quad
\hat{\bm A}\hat{\bm x}\leq\hat{\bm b},\quad
\bm E\hat{\bm x}=\bm f .
\label{eq:app_eq_qp}
\end{equation}
A pivoted QR factorization of \(\bm E^{\top}\) gives the rank of
\(\bm E\), a point \(\bm x_0\) with \(\bm E\bm x_0=\bm f\), and a matrix
\(\bm Z\) whose orthonormal columns span the null space of \(\bm E\). If
\(\|\bm E\bm x_0-\bm f\|\) exceeds the tolerance, the equalities are
inconsistent and the problem is reported infeasible. Otherwise every
point satisfying the equalities can be written as
\begin{equation}
\hat{\bm x}=\bm x_0+\bm Z\bm x .
\label{eq:app_nullspace}
\end{equation}
Substituting \eqref{eq:app_nullspace} into \eqref{eq:app_eq_qp} removes
the equalities and gives a problem of the form \eqref{eq:original_qp}
with
\begin{equation}
\bm Q=\bm Z^{\top}\hat{\bm Q}\bm Z,\qquad
\bm c=\bm Z^{\top}\!\left(\hat{\bm Q}\bm x_0+\hat{\bm c}\right),\qquad
\bm A=\hat{\bm A}\bm Z,\qquad
\bm b=\hat{\bm b}-\hat{\bm A}\bm x_0 .
\label{eq:app_reduced_data}
\end{equation}
The reduced problem has one variable for each direction left free by
the equalities. Once it is solved, \(\hat{\bm x}\) follows from
\eqref{eq:app_nullspace}, and the equality multipliers are recovered
from the stationarity condition of \eqref{eq:app_eq_qp}.

As an example, consider
\begin{equation*}
\underset{\hat{\bm x}\in\mathbb R^2}{\operatorname{minimize}}\quad
\frac12\left(\hat x_1^2+\hat x_2^2\right)
\qquad\text{subject to}\quad
\hat x_1\leq 0.5,\quad \hat x_1+\hat x_2=2 .
\end{equation*}
Here \(\bm x_0=(1,1)\) and \(\bm Z=(1,-1)^{\top}/\sqrt2\), so the
feasible points are \(\hat{\bm x}=(1+x/\sqrt2,\,1-x/\sqrt2)\) for a
scalar \(x\). From \eqref{eq:app_reduced_data}, the reduced problem is
to minimize \(\frac12x^2\) subject to \(x/\sqrt2\leq-0.5\). Its solution
is \(x=-1/\sqrt2\), which gives \(\hat{\bm x}=(0.5,1.5)\).

\section{Preprocessing}
\label{app:preprocessing}

\subsection{Ruiz Equilibration}

The multiplier QP \eqref{eq:multiplier_based_qp} is scaled before
encoding so that its coefficients have similar magnitudes. Following the
scaling used in OSQP~\citep{stellato2020osqp}, the scaling is applied to
the bordered matrix
\begin{equation}
\bm K=
\begin{bmatrix}
\bm M & \bm I\\
\bm I & \bm 0
\end{bmatrix},
\label{eq:app_ruiz_matrix}
\end{equation}
whose identity blocks represent the bounds \(\bm\lambda\geq\bm 0\). At
each iteration, every column of \(\bm K\) is divided by the square root
of its largest absolute entry, with the factors limited to
\([10^{-4},10^{4}]\). The objective is then multiplied by a factor
\(\gamma>0\) that brings the largest coefficient close to one. After 10
iterations, the accumulated factors form a positive diagonal matrix
\(\bm D\), and the scaled problem
\eqref{eq:ruiz_scaled_qp} has the data
\begin{equation}
\bm M_s=\Gamma\,\bm D\overline{\bm M}\bm D,\qquad
\bm r_s=\Gamma\,\bm D\overline{\bm r} .
\label{eq:app_ruiz_result}
\end{equation}
Its solution \(\bm\mu\) is related to the solution of
\eqref{eq:multiplier_based_qp} by \(\bm\lambda=\bm D\bm\mu\). Since
\(\gamma\) only rescales the objective and every entry of \(\bm D\) is
positive, \(\lambda_i>0\) exactly when \(\mu_i>0\), so the scaling does
not change the support.

As an example, take
\begin{equation*}
\bm M=
\begin{bmatrix}
400 & 0.2\\
0.2 & 0.04
\end{bmatrix},
\qquad
\bm r=
\begin{bmatrix}
-40\\ 0.02
\end{bmatrix},
\end{equation*}
whose solution is \(\bm\lambda=(0.1,0)\) and whose condition number is
about \(10^{4}\). Ruiz scaling gives \(\bm D=\operatorname{diag}(0.096,1)\)
and \(\Gamma=0.26\), so that
\begin{equation*}
\bm M_s\approx
\begin{bmatrix}
0.96 & 0.005\\
0.005 & 0.010
\end{bmatrix},
\qquad
\bm r_s\approx
\begin{bmatrix}
-1\\ 0.005
\end{bmatrix}.
\end{equation*}
The condition number falls to about 93, and the support \(\{1\}\) is
unchanged.

\subsection{Unboundedness Test}

When \(\bm Q\) is singular, \eqref{eq:original_qp} may be unbounded
below. This happens when there is a direction \(\bm d\) with
\begin{equation}
\bm Q\bm d=\bm 0,\qquad
\bm A\bm d\leq\bm 0,\qquad
\bm c^{\top}\bm d<0,
\label{eq:app_recession}
\end{equation}
because moving from any feasible point along \(\bm d\) keeps the point
feasible, leaves the quadratic term unchanged, and decreases the
objective without limit. An unbounded problem has no KKT point, so no
candidate could be certified. Before encoding, a search is therefore
made for a direction satisfying \eqref{eq:app_recession}. If one is
found, it is checked again in the original variables together with
feasibility, and the problem is reported as unbounded or infeasible.

As an example, consider minimizing \(-x_1+\frac12x_2^2\) subject to
\(x_2\leq1\). Here \(\bm Q=\operatorname{diag}(0,1)\), and the direction
\(\bm d=(1,0)\) satisfies \(\bm Q\bm d=\bm 0\), \(\bm A\bm d=0\), and
\(\bm c^{\top}\bm d=-1\), so the problem is unbounded. Adding the
constraint \(x_1\leq3\) gives \(\bm A\bm d=(0,1)^{\top}\not\leq\bm 0\),
no such direction remains, and the problem has the solution
\(\bm x=(3,0)\).

\section{Decoding, Recovery, and Certification}
\label{app:recovery}

\subsection{Decoding Rules}

Each sample \(\bm z\) gives scaled multipliers \(\bm\mu=\bm T\bm z\)
and an energy \(\frac12\bm\mu^{\top}\bm M_s\bm\mu+\bm r_s^{\top}\bm\mu\).
Three rules turn \(\bm\mu\) into supports. The raw rule takes
\(\{i:\mu_i>0\}\). The tolerance rule takes \(\{i:\mu_i>10^{-4}\}\). The
threshold rule takes \(\{i:\mu_i/U_i>k/(2^B-1)\}\) for \(k=1,\ldots,2^B-2\), which removes multipliers that sit only a few grid levels above zero.
A support larger than \(\kappa=\min\{m_r,n\}\) keeps only the \(\kappa\)
indices with the largest \(\mu_iD_i\), since at most \(n\) constraints
can be linearly independent at a solution. Each distinct support keeps
the lowest energy of the samples that produced it. The supports from
each rule are ranked by energy, then by size. The candidate list
contains the empty set, the best 8 raw supports, the best 3 new
tolerance supports, and the best 4 new threshold supports, so at most
16 candidates are tested.

As an example, let \(m_r=3\), \(B=5\), and \(U_i=3\), so the grid
spacing is \(3/31\approx0.097\). A sample with
\(\bm\mu=(2.90,\,0,\,0.097)\) gives the raw and tolerance support
\(\{1,3\}\). Since \(\mu_3/U_3=1/31\) is not above \(k/31\) for any
\(k\geq1\), the threshold rule gives \(\{1\}\). If \(n=1\), then
\(\kappa=1\), and the support \(\{1,3\}\) is also reduced to \(\{1\}\)
because \(\mu_1D_1\) is the larger value.

\subsection{Recovery}

For each candidate \(\mathcal W\), the system \eqref{eq:bg_eqp} is
solved for \(\bm x\) and \(\bm\lambda_{\mathcal W}\). If the matrix in
\eqref{eq:bg_eqp} is singular, for example because rows of
\(\bm A_{\mathcal W}\) are linearly dependent, a least-squares solution
is used. If \(\bm x\) is unique but the multipliers are not, a
nonnegative \(\bm\lambda_{\mathcal W}\) satisfying stationarity is
sought.

As an example of the second case, consider
\begin{equation*}
\underset{\bm x\in\mathbb R^2}{\operatorname{minimize}}\quad
\frac12\|\bm x\|^2-x_1
\qquad\text{subject to}\quad
x_1\leq0,\quad x_2\leq0,\quad x_1+x_2\leq0 .
\end{equation*}
For \(\mathcal W=\{1,2,3\}\), the constraints fix \(\bm x=\bm 0\), and
stationarity requires \(\lambda_1+\lambda_3=1\) and
\(\lambda_2+\lambda_3=0\). The minimum-norm solution
\(\bm\lambda=(2/3,-1/3,1/3)\) has a negative entry, whereas the
nonnegative choice \(\bm\lambda=(1,0,0)\) satisfies all KKT conditions.

\subsection{Certification}

A candidate is accepted only if it satisfies the KKT conditions
\eqref{eq:bg_kkt} of the original problem. After the scaling of Step 1
is undone, four residuals are computed,
\begin{equation}
\begin{aligned}
r_{\mathrm{pri}}&=\max_i\,\max\{0,(\bm A\bm x-\bm b)_i\},&
r_{\mathrm{sta}}&=\|\bm Q\bm x+\bm c+\bm A^{\top}\bm\lambda\|_{\infty},\\
r_{\mathrm{dual}}&=\max_i\,\max\{0,-\lambda_i\},&
r_{\mathrm{comp}}&=\max_i\,\left|\lambda_i(\bm A\bm x-\bm b)_i\right|,
\end{aligned}
\label{eq:app_residuals}
\end{equation}
together with the equality residual and the equality terms in
stationarity when \eqref{eq:app_eq_qp} has equalities. Each residual is evaluated with the row-normalized data of Step 1 and
divided componentwise by \(\max\{1,s_i\}\), where \(s_i\) is the
magnitude of the terms that form it. For example, the violation of
inequality \(i\) is divided by \(\max\{1,\,|\bm A_{i:}|\,|\bm x|+|b_i|\}\). Each residual is therefore absolute when these terms are small and relative when they are large.
The candidate is certified when all residuals are below \(10^{-7}\).
Since row normalization divides constraint \(i\) by \(\|\bm A_{i:}\|_2\),
the corresponding violation in the original units is at most
\(10^{-7}\|\bm A_{i:}\|_2\max\{1,s_i\}\). The residuals reported in
the tables are these mixed residuals. Otherwise the next candidate is tested, and the
problem is reported as uncertified if none passes.

For the example above, the empty candidate gives \(\bm x=(1,0)\), which
violates \(x_1\leq0\) with \(r_{\mathrm{pri}}=1\) and is rejected. The
candidate \(\{1\}\) gives \(\bm x=\bm 0\) and \(\lambda_1=1\), and all
four residuals are zero, so it is certified. Constraints 2 and 3 are
also satisfied with equality at this point, but their multipliers are
zero. They are weakly active, which is why \(\{1\}\) and \(\{1,2,3\}\)
lead to the same solution.

\subsection{SVM Decoding}

For the SVM dual \eqref{eq:svm_dual}, each multiplier is assigned to one
of three sets according to its grid level. A multiplier at the lowest
level goes to \(\mathcal I_0\), one at the highest level goes to
\(\mathcal I_C\), and all others go to \(\mathcal I_F\). With
\(C=0.3\) and \(B=5\), the grid spacing is \(0.3/31\approx0.0097\), so
the values \(\widehat{\bm\alpha}=(0,\,0.145,\,0.3)\) give
\(\mathcal I_0=\{1\}\), \(\mathcal I_F=\{2\}\), and
\(\mathcal I_C=\{3\}\). The free multiplier is then recovered from
\eqref{eq:svm_recovery}.
\section{Complete Convex QP Results}
\label{app:full_results}

\begin{longtable}{lrrrrcc}
\caption{Results for all 111 convex benchmark problems. Here, \(n\) is
the number of variables, \(m\) is the number of inequality constraints,
\(|\mathcal A^{\star}|\) is the number of inequalities active at the
certified solution, \(B\) is the number of bits per multiplier, the
candidate column gives the position of the first certified candidate,
with \(\varnothing\) denoting the empty set, and
\(\|\bm r_{\mathrm{KKT}}\|_{\infty}\) is the maximum normalized KKT
residual. \texttt{CHENHARK\_N10} uses \(N=10\), \(\mathrm{NFREE}=5\),
and \(\mathrm{NDEGEN}=2\).}
\label{tab:complete-results}\\
\toprule
Problem & \(n\) & \(m\) & \(|\mathcal A^{\star}|\) & \(B\) & Candidate
& \(\|\bm r_{\mathrm{KKT}}\|_{\infty}\) \\
\midrule
\endfirsthead
\multicolumn{7}{l}{\textit{Table~\ref{tab:complete-results} continued}} \\
\toprule
Problem & \(n\) & \(m\) & \(|\mathcal A^{\star}|\) & \(B\) & Candidate
& \(\|\bm r_{\mathrm{KKT}}\|_{\infty}\) \\
\midrule
\endhead
\midrule
\multicolumn{7}{r}{\textit{Continued on next page}} \\
\endfoot
\bottomrule
\endlastfoot
\multicolumn{7}{l}{\textit{CUTEst}} \\
\texttt{ALLINQP\_N10} & 6 & 11 & 3 & 5 & 1 & \(5.55\times10^{-16}\) \\
\texttt{ALLINQP\_N100} & 84 & 134 & 56 & 5 & 1 & \(1.74\times10^{-14}\) \\
\texttt{AUG2DCQP\_10x3} & 73 & 73 & 7 & 5 & 1 & \(5.08\times10^{-15}\) \\
\texttt{AUG2DCQP\_3x10} & 73 & 73 & 2 & 5 & 1 & \(6.35\times10^{-15}\) \\
\texttt{AUG2DCQP\_3x3} & 24 & 24 & 3 & 5 & 1 & \(5.55\times10^{-16}\) \\
\texttt{AVGASA} & 8 & 26 & 5 & 5 & 1 & \(5.09\times10^{-16}\) \\
\texttt{AVGASB} & 8 & 26 & 5 & 5 & 11 & \(7.30\times10^{-16}\) \\
\texttt{BIGGSB1\_N100} & 100 & 198 & 99 & 5 & 1 & \(3.79\times10^{-15}\) \\
\texttt{BIGGSB1\_N25} & 25 & 48 & 24 & 5 & 1 & \(7.96\times10^{-15}\) \\
\texttt{BQP1VAR} & 1 & 2 & 1 & 5 & 1 & \(0\) \\
\texttt{CHENHARK\_N10} & 10 & 10 & 5 & 5 & 1 & \(2.00\times10^{-15}\) \\
\texttt{CVXBQP1\_N10} & 10 & 20 & 10 & 5 & 1 & \(0\) \\
\texttt{CVXBQP1\_N100} & 100 & 200 & 100 & 5 & 1 & \(2.78\times10^{-17}\) \\
\texttt{CVXBQP1\_N50} & 50 & 100 & 50 & 5 & 1 & \(1.39\times10^{-17}\) \\
\texttt{CVXBQP1\_N6} & 6 & 12 & 6 & 5 & 1 & \(0\) \\
\texttt{CVXQP1\_N10} & 10 & 20 & 2 & 5 & 1 & \(8.47\times10^{-16}\) \\
\texttt{CVXQP1\_N50} & 50 & 100 & 18 & 5 & 1 & \(2.36\times10^{-15}\) \\
\texttt{CVXQP3\_N50} & 50 & 100 & 10 & 5 & 2 & \(3.22\times10^{-15}\) \\
\texttt{DEGDIAG\_N10} & 11 & 11 & 11 & 5 & 1 & \(0\) \\
\texttt{DEGDIAG\_N100} & 101 & 101 & 101 & 5 & 1 & \(0\) \\
\texttt{DEGDIAG\_N50} & 51 & 51 & 51 & 5 & 1 & \(0\) \\
\texttt{DEGENQPC\_N10} & 10 & 260 & 130 & 5 & 1 & \(8.77\times10^{-16}\) \\
\texttt{DEGENQP\_N10} & 10 & 260 & 130 & 5 & 1 & \(8.77\times10^{-16}\) \\
\texttt{DEGTRID\_N10} & 11 & 11 & 1 & 5 & \(\varnothing\) & \(4.44\times10^{-16}\) \\
\texttt{DEGTRID\_N100} & 101 & 101 & 1 & 5 & \(\varnothing\) & \(1.11\times10^{-16}\) \\
\texttt{DEGTRID\_N50} & 51 & 51 & 1 & 5 & \(\varnothing\) & \(1.32\times10^{-15}\) \\
\texttt{DIAGPQB\_N10} & 10 & 20 & 0 & 5 & \(\varnothing\) & \(1.39\times10^{-17}\) \\
\texttt{DIAGPQB\_N100} & 100 & 200 & 0 & 5 & \(\varnothing\) & \(1.73\times10^{-18}\) \\
\texttt{DIAGPQB\_N50} & 50 & 100 & 0 & 5 & \(\varnothing\) & \(3.47\times10^{-18}\) \\
\texttt{DIAGPQE\_N10} & 10 & 20 & 0 & 5 & \(\varnothing\) & \(0\) \\
\texttt{DIAGPQE\_N100} & 100 & 200 & 0 & 5 & \(\varnothing\) & \(1.73\times10^{-18}\) \\
\texttt{DIAGPQE\_N50} & 50 & 100 & 0 & 5 & \(\varnothing\) & \(3.47\times10^{-18}\) \\
\texttt{DIAGPQT\_N10} & 10 & 20 & 0 & 5 & \(\varnothing\) & \(1.39\times10^{-17}\) \\
\texttt{DIAGPQT\_N100} & 100 & 200 & 0 & 5 & \(\varnothing\) & \(1.73\times10^{-18}\) \\
\texttt{DIAGPQT\_N50} & 50 & 100 & 0 & 5 & \(\varnothing\) & \(3.47\times10^{-18}\) \\
\texttt{GOULDQP3\_K50} & 99 & 198 & 26 & 7 & 2 & \(5.32\times10^{-15}\) \\
\texttt{GRIDNETA\_L2} & 46 & 24 & 4 & 5 & 1 & \(3.63\times10^{-15}\) \\
\texttt{GRIDNETA\_L4} & 132 & 41 & 4 & 5 & 1 & \(1.86\times10^{-14}\) \\
\texttt{GRIDNETC\_L2} & 60 & 20 & 4 & 5 & 1 & \(8.34\times10^{-15}\) \\
\texttt{GRIDNETC\_L4} & 180 & 60 & 8 & 5 & 1 & \(3.76\times10^{-14}\) \\
\texttt{HS21MOD} & 7 & 9 & 2 & 5 & 1 & \(0\) \\
\texttt{HS3} & 2 & 1 & 1 & 5 & 1 & \(0\) \\
\texttt{HS35I} & 3 & 7 & 1 & 5 & 1 & \(1.81\times10^{-16}\) \\
\texttt{HS3MOD} & 2 & 1 & 1 & 5 & 1 & \(0\) \\
\texttt{HS76I} & 4 & 11 & 2 & 5 & 1 & \(6.94\times10^{-16}\) \\
\texttt{HUES-MOD\_K10} & 10 & 10 & 0 & 5 & \(\varnothing\) & \(4.47\times10^{-14}\) \\
\texttt{HUESTIS\_K10} & 10 & 10 & 0 & 5 & \(\varnothing\) & \(4.47\times10^{-14}\) \\
\texttt{JNLBRNG1} & 4 & 4 & 2 & 5 & 1 & \(2.64\times10^{-16}\) \\
\texttt{NOBNDTOR\_Q2} & 4 & 4 & 2 & 5 & 1 & \(2.50\times10^{-16}\) \\
\texttt{NOBNDTOR\_Q5} & 64 & 64 & 16 & 5 & 1 & \(5.57\times10^{-16}\) \\
\texttt{OSLBQP} & 8 & 11 & 7 & 5 & 1 & \(0\) \\
\texttt{PENTDI\_N100} & 100 & 100 & 98 & 5 & 1 & \(3.96\times10^{-15}\) \\
\texttt{PENTDI\_N50} & 50 & 50 & 48 & 5 & 1 & \(2.35\times10^{-15}\) \\
\texttt{SIM2BQP} & 1 & 2 & 1 & 5 & 1 & \(0\) \\
\texttt{SIMBQP} & 2 & 2 & 1 & 5 & 1 & \(0\) \\
\texttt{STCQP1\_P2} & 5 & 10 & 0 & 5 & \(\varnothing\) & \(1.67\times10^{-16}\) \\
\texttt{STCQP1\_P4} & 17 & 34 & 0 & 5 & \(\varnothing\) & \(3.33\times10^{-16}\) \\
\texttt{STCQP1\_P6} & 65 & 130 & 0 & 5 & \(\varnothing\) & \(2.02\times10^{-15}\) \\
\texttt{STCQP1\_P8} & 257 & 514 & 9 & 5 & 1 & \(1.47\times10^{-14}\) \\
\texttt{STCQP2\_P2} & 5 & 10 & 0 & 5 & \(\varnothing\) & \(1.67\times10^{-16}\) \\
\texttt{STCQP2\_P4} & 17 & 34 & 0 & 5 & \(\varnothing\) & \(4.44\times10^{-16}\) \\
\texttt{STCQP2\_P6} & 65 & 130 & 0 & 5 & \(\varnothing\) & \(3.77\times10^{-15}\) \\
\texttt{STCQP2\_P8} & 257 & 514 & 2 & 5 & 1 & \(3.66\times10^{-15}\) \\
\texttt{TORSION1\_Q2} & 4 & 8 & 4 & 5 & 1 & \(2.64\times10^{-16}\) \\
\texttt{TORSION1\_Q3} & 16 & 32 & 12 & 5 & 1 & \(2.15\times10^{-16}\) \\
\texttt{TORSION1\_Q4} & 36 & 72 & 16 & 5 & 1 & \(1.12\times10^{-15}\) \\
\texttt{TORSION1\_Q5} & 64 & 128 & 32 & 8 & 1 & \(2.93\times10^{-16}\) \\
\texttt{TORSION2\_Q2} & 4 & 8 & 4 & 5 & 1 & \(2.64\times10^{-16}\) \\
\texttt{TORSION2\_Q5} & 64 & 128 & 32 & 8 & 1 & \(2.93\times10^{-16}\) \\
\texttt{TORSION3\_Q2} & 4 & 8 & 4 & 5 & 1 & \(1.87\times10^{-16}\) \\
\texttt{TORSION3\_Q5} & 64 & 128 & 52 & 8 & 1 & \(4.27\times10^{-16}\) \\
\texttt{TORSION4\_Q2} & 4 & 8 & 4 & 5 & 1 & \(1.87\times10^{-16}\) \\
\texttt{TORSION4\_Q5} & 64 & 128 & 52 & 8 & 1 & \(4.27\times10^{-16}\) \\
\texttt{TORSION5\_Q2} & 4 & 8 & 4 & 5 & 1 & \(1.73\times10^{-16}\) \\
\texttt{TORSION6\_Q2} & 4 & 8 & 4 & 5 & 1 & \(1.73\times10^{-16}\) \\
\texttt{TORSION6\_Q5} & 64 & 128 & 64 & 8 & 10 & \(6.94\times10^{-16}\) \\
\texttt{TORSIONA\_Q2} & 4 & 8 & 0 & 5 & \(\varnothing\) & \(2.78\times10^{-17}\) \\
\texttt{TORSIONA\_Q5} & 64 & 128 & 24 & 8 & 1 & \(6.68\times10^{-16}\) \\
\texttt{TORSIONB\_Q2} & 4 & 8 & 0 & 5 & \(\varnothing\) & \(0\) \\
\texttt{TORSIONB\_Q5} & 64 & 128 & 24 & 8 & 1 & \(6.68\times10^{-16}\) \\
\texttt{TORSIONC\_Q2} & 4 & 8 & 4 & 5 & 1 & \(3.19\times10^{-16}\) \\
\texttt{TORSIONC\_Q5} & 64 & 128 & 48 & 5 & 2 & \(4.82\times10^{-16}\) \\
\texttt{TORSIOND\_Q2} & 4 & 8 & 4 & 5 & 1 & \(3.19\times10^{-16}\) \\
\texttt{TORSIOND\_Q5} & 64 & 128 & 48 & 5 & 2 & \(4.82\times10^{-16}\) \\
\texttt{TORSIONE\_Q2} & 4 & 8 & 4 & 5 & 1 & \(2.31\times10^{-16}\) \\
\texttt{TORSIONE\_Q5} & 64 & 128 & 64 & 8 & 2 & \(8.33\times10^{-16}\) \\
\texttt{TORSIONF\_Q2} & 4 & 8 & 4 & 5 & 1 & \(2.31\times10^{-16}\) \\
\texttt{TORSIONF\_Q5} & 64 & 128 & 64 & 8 & 2 & \(8.33\times10^{-16}\) \\
\texttt{TWOD\_N2} & 22 & 44 & 7 & 5 & 1 & \(1.11\times10^{-16}\) \\
\texttt{UBH1\_N10} & 87 & 66 & 0 & 5 & \(\varnothing\) & \(5.69\times10^{-13}\) \\
\midrule
\multicolumn{7}{l}{\textit{Maros--M\'esz\'aros}} \\
\texttt{CVXQP3\_S} & 100 & 200 & 51 & 5 & 6 & \(8.40\times10^{-12}\) \\
\texttt{DUAL1} & 85 & 170 & 22 & 11 & 1 & \(1.25\times10^{-15}\) \\
\texttt{DUAL2} & 96 & 192 & 4 & 7 & 1 & \(9.55\times10^{-17}\) \\
\texttt{DUAL3} & 111 & 222 & 14 & 9 & 1 & \(1.09\times10^{-16}\) \\
\texttt{DUAL4} & 75 & 150 & 13 & 5 & 1 & \(1.47\times10^{-16}\) \\
\texttt{DUALC1} & 8 & 231 & 6 & 5 & 7 & \(1.42\times10^{-12}\) \\
\texttt{DUALC5} & 8 & 293 & 3 & 5 & 1 & \(4.16\times10^{-16}\) \\
\texttt{GENHS28} & 10 & 0 & 0 & 5 & \(\varnothing\) & \(3.33\times10^{-16}\) \\
\texttt{HS21} & 2 & 5 & 1 & 5 & 1 & \(0\) \\
\texttt{HS268} & 5 & 5 & 1 & 5 & \(\varnothing\) & \(3.38\times10^{-14}\) \\
\texttt{HS35} & 3 & 4 & 1 & 5 & 1 & \(1.81\times10^{-16}\) \\
\texttt{HS35MOD} & 3 & 3 & 1 & 5 & \(\varnothing\) & \(0\) \\
\texttt{HS51} & 5 & 0 & 0 & 5 & \(\varnothing\) & \(3.40\times10^{-16}\) \\
\texttt{HS52} & 5 & 0 & 0 & 5 & \(\varnothing\) & \(1.53\times10^{-16}\) \\
\texttt{HS53} & 5 & 10 & 0 & 5 & \(\varnothing\) & \(2.98\times10^{-16}\) \\
\texttt{HS76} & 4 & 7 & 2 & 5 & 1 & \(6.94\times10^{-16}\) \\
\texttt{LOTSCHD} & 12 & 12 & 5 & 5 & 1 & \(8.53\times10^{-14}\) \\
\texttt{PRIMALC5} & 287 & 286 & 282 & 5 & 6 & \(1.33\times10^{-16}\) \\
\texttt{QPTEST} & 2 & 5 & 1 & 5 & 1 & \(1.33\times10^{-16}\) \\
\texttt{TAME} & 2 & 2 & 0 & 5 & \(\varnothing\) & \(7.85\times10^{-17}\) \\
\texttt{ZECEVIC2} & 2 & 6 & 1 & 5 & 5 & \(0\) \\
\end{longtable}

\clearpage
\section{Algorithm and Solver Settings}
\label{supp:settings}

Table~\ref{tab:supp_settings} lists the settings of Algorithm 1 used for the convex benchmark of Section~\ref{sec:convex_results}. Unless stated otherwise, the same settings were used in the other studies, and Table~\ref{tab:supp_study_settings} lists the settings that differ between studies.

\begin{table}[h]
\centering
\caption{Settings of Algorithm~\ref{alg:convex_qubo_qp} for the convex benchmark.}
\label{tab:supp_settings}
\begin{tabular}{lc}
\toprule
Setting & Value \\
\midrule
Bits per multiplier \(B\) & 5, raised to 7, 8, 9, or 11 where stated \\
Range factor in \eqref{eq:encoding_range} & 3 \\
Minimum range fraction in \eqref{eq:encoding_range} & \(10^{-2}\) \\
\(\varepsilon_M\) in \eqref{eq:coordinate_estimate} & \(10^{-9}\) \\
Tikhonov parameter \(\delta\) & \(10^{-4}\max\{\lambda_{\max}(\bm Q),1\}\) \\
Ruiz iterations, factor bounds & 10, \([10^{-4},10^{4}]\) \\
Annealing reads, sweeps, seed & 320, 200, 52001 \\
Candidates per run & \(1+8+3+4\) (empty, raw, tolerance, threshold) \\
Tolerance rule threshold & \(10^{-4}\) \\
Support cap \(\kappa\) & \(\min\{m_r,n\}\) \\
KKT tolerance \(\varepsilon\) & \(10^{-7}\) \\
\bottomrule
\end{tabular}
\end{table}

\begin{table}[h]
\centering
\caption{Settings that differ between the studies.}
\label{tab:supp_study_settings}
\begin{tabular}{lccccc}
\toprule
Study & \(B\) & Reads & Sweeps & Seeds & Ruiz \\
\midrule
Convex benchmark & 5 to 11 & 320 & 200 & 1 & yes \\
SVM, Iris & 5 & 320 & 500 & 6 & no \\
SVM, transformer & 5 & 320 & 500 & 3 & no \\
Lasso & 5 & 320 & 500 & 6 & yes \\
MPC, Van de Vusse & 6 & 60 & 200 & 3 & no \\
MPC, quadcopter & 5 & 320 & 200 & 3 & no \\
MPC, quadruple tank (SQP) & 5 & 320 & 500 & 1 & yes \\
\bottomrule
\end{tabular}
\end{table}

\clearpage
\section{Baseline Comparison by Problem}
\label{supp:baselines}

Table~\ref{tab:supp_baselines} reports, for each of the 81 problems that required a nonempty active set, the QUBO size, the position of the first certified QUBO candidate, whether projected gradient with 10, 50, 200, and \(10^4\) iterations gave a certified candidate (yes or no), the size and best relative objective gap of the penalty QUBO of the primal problem over five penalty weights, the annealing time of the multiplier QUBO, and the OSQP solution time. A penalty QUBO larger than 1600 binary variables was not built.

\begin{landscape}
{\setstretch{1.15}\small
\begin{longtable}{llrrccccrrrr}
\caption{Per-problem baseline comparison. MQ is the multiplier QUBO, PG is projected gradient with the stated number of iterations, and PQ is the penalty QUBO of the primal problem. The gap is in percent, and yes or no states whether projected gradient gave a certified candidate.}
\label{tab:supp_baselines}\\
\toprule
Problem & Suite & MQ bits & MQ cand. & PG 10 & PG 50 & PG 200 & PG \(10^4\) & PQ bits & PQ gap (\%) & MQ anneal (s) & OSQP (ms) \\
\midrule
\endfirsthead
\multicolumn{12}{l}{\textit{Table~\thetable\ (continued)}}\\
\toprule
Problem & Suite & MQ bits & MQ cand. & PG 10 & PG 50 & PG 200 & PG \(10^4\) & PQ bits & PQ gap (\%) & MQ anneal (s) & OSQP (ms) \\
\midrule
\endhead
\midrule
\multicolumn{12}{r}{\textit{continued on next page}}\\
\endfoot
\bottomrule
\endlastfoot
\texttt{ALLINQP\_N10} & CUTEst & 35 & 1 & yes & yes & yes & yes & 60 & 7.5 & 0.12 & 1.1 \\
\texttt{ALLINQP\_N100} & CUTEst & 620 & 1 & no & no & no & yes & 980 & infeasible & 59.54 & 1.6 \\
\texttt{AUG2DCQP\_10x3} & CUTEst & 365 & 1 & yes & yes & yes & yes & 580 & infeasible & 12.96 & 1.1 \\
\texttt{AUG2DCQP\_3x10} & CUTEst & 365 & 1 & yes & yes & yes & yes & 580 & infeasible & 12.59 & 17.5 \\
\texttt{AUG2DCQP\_3x3} & CUTEst & 120 & 1 & yes & yes & yes & yes & 195 & 21.6 & 1.74 & 0.9 \\
\texttt{AVGASA} & CUTEst & 130 & 1 & no & no & yes & yes & 170 & infeasible & 1.49 & 1.0 \\
\texttt{AVGASB} & CUTEst & 130 & 11 & no & yes & yes & yes & 170 & infeasible & 1.98 & 1.3 \\
\texttt{BIGGSB1\_N100} & CUTEst & 990 & 1 & yes & yes & yes & yes & 1490 & infeasible & 181.77 & 23.0 \\
\texttt{BIGGSB1\_N25} & CUTEst & 240 & 1 & yes & yes & yes & yes & 365 & infeasible & 7.01 & 1.4 \\
\texttt{BQP1VAR} & CUTEst & 10 & 1 & yes & yes & yes & yes & 15 & 3.4 & 0.07 & 0.9 \\
\texttt{CHENHARK\_N10} & CUTEst & 50 & 1 & yes & yes & yes & yes & 100 & 3.5 & 0.41 & 1.1 \\
\texttt{CVXBQP1\_N10} & CUTEst & 100 & 1 & yes & yes & yes & yes & 150 & 62.1 & 0.59 & 1.0 \\
\texttt{CVXBQP1\_N100} & CUTEst & 1000 & 1 & yes & yes & yes & yes & 1500 & infeasible & 61.15 & 14.0 \\
\texttt{CVXBQP1\_N50} & CUTEst & 500 & 1 & yes & yes & yes & yes & 750 & infeasible & 11.72 & 1.6 \\
\texttt{CVXBQP1\_N6} & CUTEst & 60 & 1 & yes & yes & yes & yes & 90 & 13.8 & 0.21 & 3.3 \\
\texttt{CVXQP1\_N10} & CUTEst & 90 & 1 & yes & yes & yes & yes & 115 & 5.2 & 0.95 & 1.0 \\
\texttt{CVXQP1\_N50} & CUTEst & 490 & 1 & no & no & yes & yes & 615 & 412.5 & 25.72 & 1.3 \\
\texttt{CVXQP3\_N50} & CUTEst & 460 & 2 & no & yes & yes & yes & 530 & 127.1 & 20.04 & 1.4 \\
\texttt{DEGDIAG\_N10} & CUTEst & 55 & 1 & yes & yes & yes & yes & 110 & 146.3 & 0.26 & 13.6 \\
\texttt{DEGDIAG\_N100} & CUTEst & 505 & 1 & yes & yes & yes & yes & 1010 & 371.4 & 1.85 & 1.2 \\
\texttt{DEGDIAG\_N50} & CUTEst & 255 & 1 & yes & yes & yes & yes & 510 & 319.6 & 0.94 & 13.2 \\
\texttt{DEGENQPC\_N10} & CUTEst & 350 & 1 & no & no & no & no & 375 & 34.2 & 6.19 & 1.7 \\
\texttt{DEGENQP\_N10} & CUTEst & 350 & 1 & no & no & no & no & 375 & 34.2 & 6.43 & 1.7 \\
\texttt{GOULDQP3\_K50} & CUTEst & 1386 & 1 & no & yes & yes & yes & 1240 & infeasible & 296.66 & 2.3 \\
\texttt{GRIDNETA\_L2} & CUTEst & 60 & 1 & yes & yes & yes & yes & 115 & 767.6 & 0.62 & 21.9 \\
\texttt{GRIDNETA\_L4} & CUTEst & 110 & 1 & yes & yes & yes & yes & 275 & 208.0 & 1.84 & 15.0 \\
\texttt{GRIDNETC\_L2} & CUTEst & 100 & 1 & yes & yes & yes & yes & 225 & 44.6 & 1.38 & 17.8 \\
\texttt{GRIDNETC\_L4} & CUTEst & 300 & 1 & yes & yes & yes & yes & 705 & 781.1 & 10.11 & 22.3 \\
\texttt{HS21MOD} & CUTEst & 45 & 1 & yes & yes & yes & yes & 80 & 24.9 & 0.22 & 1.2 \\
\texttt{HS3} & CUTEst & 5 & 1 & yes & yes & yes & yes & 15 & 6.5 & 0.05 & 5.6 \\
\texttt{HS35I} & CUTEst & 35 & 1 & yes & yes & yes & yes & 50 & 0.2 & 0.35 & 1.1 \\
\texttt{HS3MOD} & CUTEst & 5 & 1 & yes & yes & yes & yes & 15 & 3.2 & 0.06 & 18.1 \\
\texttt{HS76I} & CUTEst & 55 & 1 & no & yes & yes & yes & 75 & 5.3 & 0.33 & 1.2 \\
\texttt{JNLBRNG1} & CUTEst & 20 & 1 & yes & yes & yes & yes & 40 & 1.7 & 0.10 & 25.5 \\
\texttt{NOBNDTOR\_Q2} & CUTEst & 20 & 1 & yes & yes & yes & yes & 40 & 0.3 & 0.11 & 1.3 \\
\texttt{NOBNDTOR\_Q5} & CUTEst & 320 & 1 & yes & yes & yes & yes & 640 & 15.3 & 11.50 & 13.8 \\
\texttt{OSLBQP} & CUTEst & 55 & 1 & yes & yes & yes & yes & 95 & 48.2 & 0.12 & 1.0 \\
\texttt{PENTDI\_N100} & CUTEst & 500 & 1 & yes & yes & yes & yes & 1000 & infeasible & 15.64 & 29.8 \\
\texttt{PENTDI\_N50} & CUTEst & 250 & 1 & yes & yes & yes & yes & 500 & 2184.9 & 3.57 & 21.7 \\
\texttt{SIM2BQP} & CUTEst & 10 & 1 & yes & yes & yes & yes & 15 & 0.7 & 0.07 & 1.2 \\
\texttt{SIMBQP} & CUTEst & 10 & 1 & yes & yes & yes & yes & 20 & 0.9 & 0.05 & 17.4 \\
\texttt{STCQP1\_P8} & CUTEst & 1780 & 1 & yes & yes & yes & yes & 2670 & not built & 35.95 & 23.0 \\
\texttt{STCQP2\_P8} & CUTEst & 1290 & 1 & yes & yes & yes & yes & 1935 & not built & 102.16 & 20.6 \\
\texttt{TORSION1\_Q2} & CUTEst & 40 & 1 & yes & yes & yes & yes & 60 & 0.3 & 0.31 & 1.2 \\
\texttt{TORSION1\_Q3} & CUTEst & 160 & 1 & yes & yes & yes & yes & 240 & 1.0 & 2.57 & 1.1 \\
\texttt{TORSION1\_Q4} & CUTEst & 360 & 1 & yes & yes & yes & yes & 540 & 13.6 & 14.23 & 1.7 \\
\texttt{TORSION1\_Q5} & CUTEst & 1024 & 1 & no & yes & yes & yes & 960 & 16.8 & 179.39 & 1.4 \\
\texttt{TORSION2\_Q2} & CUTEst & 40 & 1 & yes & yes & yes & yes & 60 & 0.3 & 0.29 & 1.1 \\
\texttt{TORSION2\_Q5} & CUTEst & 1024 & 1 & no & yes & yes & yes & 960 & 16.8 & 175.50 & 2.1 \\
\texttt{TORSION3\_Q2} & CUTEst & 40 & 1 & yes & yes & yes & yes & 60 & 5.3 & 0.31 & 1.1 \\
\texttt{TORSION3\_Q5} & CUTEst & 1024 & 1 & no & yes & yes & yes & 960 & 33.8 & 200.20 & 1.3 \\
\texttt{TORSION4\_Q2} & CUTEst & 40 & 1 & yes & yes & yes & yes & 60 & 5.3 & 0.28 & 0.9 \\
\texttt{TORSION4\_Q5} & CUTEst & 1024 & 1 & no & yes & yes & yes & 960 & 33.8 & 188.92 & 7.6 \\
\texttt{TORSION5\_Q2} & CUTEst & 40 & 1 & yes & yes & yes & yes & 60 & 2.7 & 0.35 & 17.5 \\
\texttt{TORSION6\_Q2} & CUTEst & 40 & 1 & yes & yes & yes & yes & 60 & 2.7 & 0.43 & 17.8 \\
\texttt{TORSION6\_Q5} & CUTEst & 1024 & 10 & no & no & yes & yes & 960 & 79.9 & 204.62 & 1.4 \\
\texttt{TORSIONA\_Q5} & CUTEst & 1024 & 1 & yes & yes & yes & yes & 960 & 15.1 & 111.69 & 2.0 \\
\texttt{TORSIONB\_Q5} & CUTEst & 1024 & 1 & yes & yes & yes & yes & 960 & 15.1 & 108.93 & 11.5 \\
\texttt{TORSIONC\_Q2} & CUTEst & 40 & 1 & yes & yes & yes & yes & 60 & 0.5 & 0.33 & 1.4 \\
\texttt{TORSIONC\_Q5} & CUTEst & 640 & 3 & no & yes & yes & yes & 960 & 28.6 & 53.41 & 13.8 \\
\texttt{TORSIOND\_Q2} & CUTEst & 40 & 1 & yes & yes & yes & yes & 60 & 0.5 & 0.27 & 21.6 \\
\texttt{TORSIOND\_Q5} & CUTEst & 640 & 3 & no & yes & yes & yes & 960 & 28.6 & 55.00 & 1.7 \\
\texttt{TORSIONE\_Q2} & CUTEst & 40 & 1 & yes & yes & yes & yes & 60 & 1.7 & 0.27 & 1.7 \\
\texttt{TORSIONE\_Q5} & CUTEst & 1024 & 2 & no & yes & yes & yes & 960 & 67.1 & 117.86 & 5.6 \\
\texttt{TORSIONF\_Q2} & CUTEst & 40 & 1 & yes & yes & yes & yes & 60 & 1.7 & 0.39 & 0.9 \\
\texttt{TORSIONF\_Q5} & CUTEst & 1024 & 2 & no & yes & yes & yes & 960 & 67.1 & 111.82 & 1.5 \\
\texttt{TWOD\_N2} & CUTEst & 150 & 1 & yes & yes & yes & yes & 210 & 1.1 & 0.54 & 17.9 \\
\texttt{CVXQP3\_S} & MM & 720 & 5 & no & no & no & yes & 845 & 644.2 & 47.36 & 18.0 \\
\texttt{DUAL1} & MM & 1870 & 1 & no & no & yes & yes & 1270 & infeasible & 424.28 & 4.2 \\
\texttt{DUAL2} & MM & 1344 & 1 & yes & yes & yes & yes & 1435 & infeasible & 242.41 & 14.7 \\
\texttt{DUAL3} & MM & 1998 & 1 & yes & yes & yes & yes & 1660 & not built & 399.74 & 6.7 \\
\texttt{DUAL4} & MM & 750 & 1 & yes & yes & yes & yes & 1120 & infeasible & 51.57 & 18.5 \\
\texttt{DUALC1} & MM & 1155 & 7 & no & no & no & yes & 1195 & infeasible & 249.71 & 21.7 \\
\texttt{DUALC5} & MM & 700 & 1 & no & yes & yes & yes & 735 & 0.4 & 40.95 & 1.4 \\
\texttt{HS21} & MM & 25 & 1 & yes & yes & yes & yes & 35 & 1.2 & 0.13 & 1.0 \\
\texttt{HS35} & MM & 20 & 1 & yes & yes & yes & yes & 35 & 0.2 & 0.09 & 0.7 \\
\texttt{HS76} & MM & 35 & 1 & no & yes & yes & yes & 55 & 5.3 & 0.15 & 1.1 \\
\texttt{LOTSCHD} & MM & 45 & 1 & no & no & no & yes & 70 & 51.9 & 0.19 & 1.3 \\
\texttt{PRIMALC5} & MM & 1430 & 6 & no & no & no & no & 2865 & not built & 24.90 & 18.4 \\
\texttt{QPTEST} & MM & 25 & 1 & yes & yes & yes & yes & 35 & 0.6 & 0.15 & 1.3 \\
\texttt{ZECEVIC2} & MM & 30 & 5 & no & no & no & no & 40 & 9.8 & 0.25 & 1.0 \\

\end{longtable}}
\end{landscape}

\clearpage
\section{Model Predictive Control Case Data}
\label{supp:mpc}

The quadruple-tank model \eqref{eq:quadtank} uses the parameters of the minimum-phase operating point of \citet{johansson2000quadruple}, listed in Table~\ref{tab:supp_quadtank}, with \(g=981~\mathrm{cm\,s^{-2}}\). The Van de Vusse case uses the discrete matrices \eqref{eq:vdv_model} published by \citet{scokaert1998constrained}, and the quadcopter case uses the model, weights, and bounds of the OSQP example \citep{stellato2020osqp} without change.

\begin{table}[h]
\centering
\caption{Quadruple-tank parameters and MPC settings.}
\label{tab:supp_quadtank}
\begin{tabular}{lcc}
\toprule
Quantity & Symbol & Value \\
\midrule
Cross-sections of tanks 1 and 3 & \(A_1, A_3\) & 28 cm\(^2\) \\
Cross-sections of tanks 2 and 4 & \(A_2, A_4\) & 32 cm\(^2\) \\
Outlet areas of tanks 1 and 3 & \(a_1, a_3\) & 0.071 cm\(^2\) \\
Outlet areas of tanks 2 and 4 & \(a_2, a_4\) & 0.057 cm\(^2\) \\
Pump gains & \(k_1, k_2\) & 3.33, 3.35 cm\(^3\)\,V\(^{-1}\)\,s\(^{-1}\) \\
Valve splits & \(\gamma_1, \gamma_2\) & 0.70, 0.60 \\
Initial levels & \(h_0\) & (12.4, 12.7, 1.8, 1.4) cm \\
Set points & \(h_1, h_2\) & 16 cm \\
Sampling time, horizon & \(T_s, N\) & 15 s, 10 \\
Integration & & fourth-order Runge--Kutta, 5 substeps \\
Input bounds & \(v_i\) & \([0, 5]\) V \\
Upper-tank limits & \(h_3, h_4\) & \(\leq 2.5\) cm \\
Stage weights & & 1 on \((h_1,h_2)\) tracking, 0.1 on input deviation \\
\bottomrule
\end{tabular}
\end{table}

\clearpage
\section{Sensitivity of the Transformer Classifier to \texorpdfstring{\(C\)}{C}}
\label{supp:svm_c}

The transformer classifier of Section~\ref{sec:svm_results} was trained with \(C=0.3\). Table~\ref{tab:supp_svm_c} repeats the five-fold group cross-validation for the values of \(C\) used for the Iris data, with the reference solutions computed by OSQP.

\begin{table}[h]
\centering
\caption{Pooled balanced accuracy of the transformer classifier for different values of \(C\).}
\label{tab:supp_svm_c}
\begin{tabular}{lcccccc}
\toprule
\(C\) & 0.01 & 0.03 & 0.1 & 0.3 & 0.5 & 1 \\
\midrule
Pooled balanced accuracy (\%) & 83.0 & 82.0 & 83.0 & 83.0 & 83.0 & 83.0 \\
\bottomrule
\end{tabular}
\end{table}

\end{document}